\documentclass[11pt]{article}
\usepackage[T1]{fontenc}
\usepackage{lmodern}
\usepackage[letterpaper,hmargin=1.05in,vmargin=1.03in]{geometry}
\usepackage{microtype,booktabs,amsmath,amssymb,amsthm}
\usepackage[unicode,colorlinks=true,allcolors=black,pdfborder={0 0 0}]{hyperref}
\hypersetup{
 pdftitle={Girth above the 4/3 benchmark for regular graphs of every fixed degree d \unichar{8805} 3},
 pdfauthor={Elias Badalov},
 pdfkeywords={girth, regular graphs, cubic Ramanujan graphs, bipartite expanders, unitary groups, regular factors}}
\numberwithin{equation}{section}
\DeclareMathOperator{\Nrd}{Nrd}
\DeclareMathOperator{\tr}{tr}
\DeclareMathOperator{\cut}{cut}
\newcommand{\Adele}{\mathbb A}
\newcommand{\ind}{\mathbf{1}}
\newtheorem{theorem}{Theorem}
\newtheorem{lemma}[theorem]{Lemma}
\begin{document}
\begin{center}
{\LARGE Girth above the \(4/3\) benchmark\\[3pt]
for regular graphs of every fixed degree \(d\ge 3\)\par}
\vspace{12pt}
{\large Elias Badalov}\\[3pt]
Independent researcher\\
\href{mailto:ebadal.research@gmail.com}{ebadal.research@gmail.com}\\[3pt]
December 29, 2026
\end{center}

\begin{abstract}
For every fixed integer \(d\ge 3\), we construct a sequence of
connected simple bipartite \(d\)-regular graphs with \(n\) vertices,
\(n\to\infty\), and girth at least \((69/50)\log_{d-1} n-O_d(1)\).
Here \(n\) counts both parts and the orders are not prescribed.
For each prime power \(q\), our arithmetic graphs of degree \(q+1\)
have girth \((3/2)\log_q n+O_q(1)\). When \(q\) is prime,
these same graphs are Ramanujan. In particular, we give an explicit
cubic Ramanujan family on two copies of
\(\mathrm{SL}_3(\mathbb Z/17^j\mathbb Z)\) and determine its girth
and full automorphism group for every \(j\ge1\).
We prove the arithmetic girth lower bound by relating the reduced
norm of \(g-1\) to the displacement of a congruence element \(g\)
on a ramified unitary tree. We obtain a matching upper bound
for these arithmetic families by prescribing the trace of \(g\).
For every sufficiently large fixed \(d\), we can attain the
\(69/50\) lower bound with \(|\lambda|\le 2\sqrt{d-1}+C d^{21/80}\)
for every adjacency eigenvalue \(\lambda\) other than \(\pm d\),
with \(C\) absolute. We select a regular spanning subgraph by
matrix discrepancy and an integral flow.
\end{abstract}

\section{Introduction}

How large can the girth of a \(d\)-regular graph on \(n\) vertices be
when \(d\ge3\) is fixed? If the shortest cycle has length \(g\),
the nonbacktracking paths of lengths at most \(r\) from one vertex
have distinct endpoints whenever \(2r<g\). Thus
\(n\ge 1+d\sum_{i=0}^{r-1}(d-1)^i\), giving the upper bound
\(g\le 2\log_{d-1}n+O_d(1)\).
The problem is to approach this coefficient of two from below
along sequences of growing order.

\begin{theorem}\label{thm:all}
For every fixed integer \(d\ge3\), there is a sequence of connected
simple bipartite \(d\)-regular graphs of orders \(n\to\infty\) and
girth at least \((69/50)\log_{d-1}n-O_d(1)\).
\end{theorem}

This answers the question of Double Agent \cite[\S9(5)]{Double}
on improving \(4/3\) in every degree. The margin \(7/150\) is
independent of the degree. Throughout, \(n\) counts all vertices
of the connected graph under consideration.

The next result combines a larger girth coefficient with the Ramanujan bound.
In a connected bipartite \(d\)-regular graph the sum and difference
of the two part indicators span the simple eigenspaces for \(d\)
and \(-d\), respectively. We call the graph \emph{Ramanujan} if
all other adjacency eigenvalues have absolute value at most
\(2\sqrt{d-1}\).

\begin{theorem}\label{thm:cubic}
For each rational prime \(p\), there is a sequence of connected simple
bipartite \((p+1)\)-regular Ramanujan graphs of orders \(n\to\infty\)
and girth at least \((3/2)\log_p n-O_p(1)\).
In particular, the cubic graphs have girth at least
\((3/2)\log_2 n-O(1)\) and \(|\lambda|\le2\sqrt2\) off \(\pm3\).
\end{theorem}

\begin{theorem}\label{thm:joint}
For every sufficiently large fixed \(d\), the sequence in
Theorem~\ref{thm:all} can be chosen so that every adjacency eigenvalue
other than the trivial pair \(\pm d\) satisfies
\[
 |\lambda|\le2\sqrt{d-1}+C d^{21/80},
\]
where \(C\) is absolute.
\end{theorem}

The error in Theorem~\ref{thm:joint} is uniform in the order.
Relative to \(\sqrt d\) it is \(O(d^{-19/80})\) as the degree grows.
For each \(d\), we use one prime \(p\) and select a spanning factor
separately in each graph from Theorem~\ref{thm:cubic}.

\subsection{A concrete cubic sequence}

In the cubic case the construction admits a short description.
For \(S_j=\mathrm{SL}_3(\mathbb Z/17^j\mathbb Z)\), \(j\ge1\), we give two
matrices \(A_j,B_j\) such that each \(x\) in the first copy of
\(S_j\) has neighbors \(x,xA_j,xA_jB_j\) in the second.
For example, at \(j=1\) the graph has \(13\,900\,409\,856\)
vertices and girth \(46\). For \(j\ge2\) its girth is
\[
 4\left\lceil 3j\log_2 17-\log_2(3\sqrt3/2)\right\rceil-2 .
\]
The full automorphism group is \(S_j\times C_3\), where \(C_3\) is cyclic of order three. It acts
regularly on the edges and has the two parts as its vertex
orbits. Thus the graphs are semisymmetric. See
Theorems~\ref{thm:example}, \ref{thm:cubic-symmetry}
and~\ref{thm:closed}.

\subsection{Previous girth and spectral bounds}

Margulis \cite{Margulis} obtained the asymptotic coefficient \(4/3\)
in degree \(p+1\) for primes \(p\).
For suitable primes the bipartite graphs of Lubotzky, Phillips
and Sarnak \cite[Theorems~3.4 and~4.1]{LPS} give \(4/3\) with
bounded additive loss and satisfy the Ramanujan bound. In degree three, the
sextet construction is due to Biggs and Hoare \cite{BiggsHoare}.
For bipartite sextet graphs, Weiss \cite{Weiss} proved
\(g>(4/3)\log_2 n-2\), as recalled by Bernstine and Linial
\cite[\S1]{BernstineLinial}. See also
Lazebnik, Ustimenko and Woldar \cite[Theorem~3.2]{LUW}.
Dahan \cite[Theorem~1.1 and Lemmas~2.5, 2.10]{Dahan} lowers the
degree of quaternionic Cayley graphs by restricting the generators.
Ramos \cite[Theorems~1, 5 and~21]{Ramos} gives examples in degrees
five and six and an exact girth criterion for admissible congruence families
from quaternion orders of class number one.
In the bipartite case of a nonsquare determinant modulo the
prime, the girth estimate for the icosian families gives the
coefficient \(4/3\), since the order is at most cubic in the
residue field size.

\paragraph{Degree reduction from the \(8/5\) families.}
Double Agent \cite[Theorem~1.1]{Double} obtains the coefficient
\(8/5\) in degree \(s^3+1\) for each prime power \(s\).
Lowering the degree by deleting perfect matchings, as in
Ellis and Linial \cite[(2)--(3)]{EL}, already gives more than
\(4/3\) in all but finitely many degrees.
Indeed, set \(x=d-1\) and let \(s\) be the least prime power
with \(s^3\ge x\). Keeping \(d\) matchings and taking a component
gives the coefficient
\[
 \frac85\,\frac{\log x}{\log(s^3)} ,
\]
by the argument in Section~\ref{sec:degrees}. This exceeds \(4/3\)
exactly when \(x^2>s^5\). It leaves exactly twenty degrees without a strict improvement, namely
\[
 3\text{--}6,\qquad 10\text{--}16,\qquad
 29\text{--}33,\qquad 127\text{--}130 .
\]
For \(x\le343\) this follows by taking \(s=2,3,4,5,7\) in turn.
For \(x>343\) we have \(s\le(5/4)x^{1/3}\), by the successive ratios
in \(7,8,9,11,13,16,19,23,25\) and then by Nagura's theorem
\cite[p.~180]{Nagura}. Now \(x>(5/4)^{15}\) suffices.
For \(d=3\) this calculation gives just \(8/15\).
These comparisons concern the guarantee obtained by degree reduction.
They give no upper bound on the girth of the resulting graphs.

\paragraph{Girth and spectrum together.}
Chiu \cite{Chiu} constructed cubic Ramanujan graphs and
Morgenstern \cite{Morgenstern} treated degree \(q+1\) for every
prime power \(q\). For even \(q\), Tillich and Z\'emor
\cite[\S3.3]{Tillich} give girth at least \((4/3)\log_q n-O(1)\)
for the bipartite double covers of the Morgenstern graphs studied
there. The covers remain Ramanujan, with the original eigenvalues
and their negatives. Marcus, Spielman and Srivastava
\cite[Theorem~5.5]{MSSI} proved the existence of bipartite
Ramanujan families in every degree \(d\ge3\).
Hall, Puder and Sawin \cite[Corollary~1.3]{HPS} control the new
eigenvalues of covers of a connected bipartite graph by the
spectral radius of its universal cover. The girth guarantee
inherited from a fixed base is constant.
In \cite[Theorem~1]{PartSize} we obtained a strict spectral bound at
every sufficiently large part size without a girth requirement.

Paredes \cite[Theorem~10]{Paredes} combines any girth coefficient
below \(1/4\) with an arbitrarily small fixed positive spectral error.
In degree \(p+1\) for \(p\ge3\) prime, McKenzie and Mohanty
\cite[Theorem~1]{MM} obtain girth at least
\((2/3-o(1))\log_p n\) with spectral error \(O(1/\log_p n)\).
Theorem~\ref{thm:joint} gives a higher girth guarantee with an error
controlled as the degree grows.

\subsection{Proof outline}

The determinant method of Double Agent
\cite[\S\S1.1 and~9(1)]{Double}
suggests a coefficient \(3/2\) in three variables. We realize this
value using a division algebra of degree three and a ramified
quadratic place. For a residue field
of order \(q\), the associated unitary group acts on a regular
tree of degree \(q+1\). A cycle in a quotient lifts to a path
from \(x\) to \(gx\) for some \(g\ne1\). Division makes the
reduced norm of \(g-1\) nonzero. At a split auxiliary place of
norm \(Q\), congruence at depth \(j\) forces divisibility at
\emph{two} primes, but the level index counts just \emph{one}
determinant-one matrix. Section~\ref{sec:arithmetic} shows that
the path has length at least \(12j\log_q Q-O(1)\) while
\(\log_q n\le8j\log_q Q+O(1)\). The quotient of these two slopes gives \(3/2\) in degree \(q+1\)
for every prime power \(q\).

The Lean sources for \cite{Double} describe how the \(8/5\) proof
adapts a \(3/2\) argument with displacement and index exponents
\((12,8)\). The archive omits the cited \(3/2\) proof.

At an inert place these groups give trees with two valencies
\(q^3+1\) and \(q+1\) \cite{BC,BFG,EFMP}. Maurischat
\cite[p.~16, before Lemma~3.16]{Maurischat} also discusses
Ramanujan quotients at a ramified place. Section~\ref{sec:exact} identifies
our deep quotients for prime \(q\) with full unitary quotients of
Dalal, M\'inguez and Zou \cite[Definition~3.1.1]{DMZ}.
Since the matrix degree is prime, their Ramanujan theorem applies
under the endoscopic classification assumptions discussed in
\cite[Theorem~3.3.1(1) and \S1.2.3]{DMZ}. For division algebras see also \cite[pp.~89, 205--206]{KMSW}.
We prove the adjacency bound independently using the three-variable
theorems of Ludwig \cite{Ludwig} and Evra, Feigon, Maurischat
and Parzanchevski \cite{EFMP}. At a second split place the algebra is division. This excludes
the exceptional representations even when the tree prime is \(2\).
The expansion question in \cite[\S9(4)]{Double} concerns that
paper's four-variable graphs. For a related conditional criterion
in composite matrix degree, see \cite[Theorem~3.3.1(2)]{DMZ},
which requires an abelian quotient at a division place.

Section~\ref{sec:degrees} lowers the degree by deleting matchings.
For the cost of one matching see de la Harpe and Musitelli
\cite[Proposition~2]{HM}, and for an application to graphs of
large girth see Satake \cite[Propositions~7 and~9]{Satake}.
In Section~\ref{sec:spectrum-adjust} we select \(k\) matchings
with error \(O(\sqrt k)\) relative to the scaled adjacency matrix.

More generally, let \(G\) be a simple bipartite \(D\)-regular
graph with second smallest Laplacian eigenvalue at least \(3D/4\).
Theorem~\ref{thm:interval} gives a cyclically ordered decomposition
into perfect matchings. For every block of \(k\) consecutive
matchings, its adjacency matrix differs from \((k/D)A_G\)
by \(O(\sqrt{\min(k,D-k)})\) in operator norm, where \(A_G\)
is the adjacency matrix of \(G\).

Section~\ref{sec:example} makes the cubic family explicit.
Section~\ref{sec:tower-sharp} constructs a short translation by
prescribing its characteristic polynomial and realizing it in the
given lattice. This proves sharpness of \(3/2\) for the parents
before deletion. A finer choice of trace gives the exact cubic
girth in Section~\ref{sec:closed}.

\section{The determinant estimate on a ramified unitary tree}\label{sec:arithmetic}

Fix a prime \(p\), an integer \(f\ge1\) and \(q=p^f\). We construct graphs of degree \(q+1\)
and girth at least \((3/2)\log_q n-O_q(1)\).
Write \(F\) for a totally real field, \(E/F\) for a totally imaginary
quadratic extension and \(v\) for a finite place ramified in \(E\),
with residue field of size \(q\). Write \(w\) for the unique place
over \(v\), and a bar for conjugation over \(F\). We distinguish three
finite places of \(F\). The tree is at \(v\), the division algebra will
be nonsplit above a split place \(b\), and the level will vary at a
good split place \(\mathfrak a\).

\subsection{Choice of the arithmetic data}

Take a monic polynomial of degree \(f\) over \(\mathbb Z\), irreducible
modulo \(p\), with distinct real roots. To obtain it, fix a monic
irreducible reduction and round the nonleading coefficients of
\(\prod_{i=1}^f(X-Ri)\) to the nearest integers in the prescribed
residue classes. After substituting \(X=RY\) and dividing by \(R^f\),
the result tends to \(\prod_i(Y-i)\), whose real roots are simple.
For large \(R\) a root generates a totally real field \(F\).
Separable reduction makes the discriminant a \(p\)-unit, so
irreducibility modulo \(p\) gives an unramified place \(v\) of
residue degree \(f\). In particular we take \(F=\mathbb Q\) for \(f=1\).
For odd \(p\) set \(c=7p+8\) and take \(E=F(\sqrt{-pc})\).
The polynomial \(X^2+pc\) is Eisenstein at \(v\). Also
\(-pc\equiv1\bmod8\), so \(E/F\) splits at every dyadic place.
For \(p=2\) take \(E=F(i)\). Here \(v\) is the only dyadic place
of \(F\), and \(1+i\) satisfies the Eisenstein polynomial
\(X^2-2X+2\) there. Thus \(E/F\) is totally imaginary quadratic
and \(v\) ramifies in both cases. The dyadic choices will be
useful in Section~\ref{sec:transfer}.

\paragraph{A cyclic division algebra.}
We use the cyclic construction in three variables
\cite[Theorem~3.2 and Example~3.3]{BFG}, \cite[\S2]{Maurischat}.
Our choice of the auxiliary field and the division argument follow
\cite[\S\S4 and~7]{Double}.
Choose a rational prime \(\ell\ne p\) splitting completely
in the normal closure of \(E(\zeta_3)\) over \(\mathbb Q\),
by Chebotarev. Thus \(\ell\equiv1\bmod 3\).
The unique cubic subfield \(L\) of \(\mathbb Q(\zeta_\ell)\) is cyclic
and real since complex conjugation has trivial image in its Galois group. It is totally ramified at \(\ell\) and unramified
elsewhere at finite places. In particular \(E\cap L=\mathbb Q\).
Put \(M=EL\), and let \(\sigma\) generate
\(\operatorname{Gal}(M/E)\). Conjugation over \(F\) extends by
the identity on \(L\) and commutes with \(\sigma\).

Choose a nondyadic finite place \(b\) of \(F\) split in \(E\) whose two primes
in \(E\) are inert in \(M\). Indeed
\(\operatorname{Gal}(M/F)\simeq C_2\times C_3\), so we can prescribe
a Frobenius trivial on \(E\) and nontrivial on \(L\).
By the Chinese remainder theorem take \(a\in\mathcal O_E\) of valuations \(1,0\)
at these two primes, in that order, and a unit at all primes over \(2\).
Put
\[
 \gamma=a/\bar a,\qquad D=M\oplus Mu\oplus Mu^2,\qquad
 u^3=\gamma,\quad uz=\sigma(z)u\quad(z\in M).
\]
This cyclic algebra is central simple of degree three over \(E\).
Indeed, commuting first with \(M\) and then with \(u\) gives center
\(E\). Over an algebraic closure the three diagonal idempotents
from \(M\) and the cyclic shift below generate the full matrix algebra.
At the first prime above \(b\), the cubic extension is unramified and
\(\gamma\) has valuation one. Explicitly, if \(v'\) is the normalized
valuation on that cubic field, give a nonzero sum
\(\sum_{j=0}^2 z_j u^j\) the value
\(\min_j(3v'(z_j)+j)\), with \(v'(0)=+\infty\).
The finite values are distinct modulo three. When two such sums
are multiplied, the two least terms give the unique product of
least value, since \(\sigma\) preserves \(v'\) and \(u^3=\gamma\).
Thus the local algebra has no zero divisors. By finite dimensionality
it is a division algebra, and so is \(D\). The two local factors at \(b\) are opposite
under the involution below. We allow additional division places.

The rules \(\tau(z)=\bar z\) on \(M\) and \(\tau(u)=u^{-1}\)
respect the relations in reverse order since \(\bar\gamma=\gamma^{-1}\).
They define a unitary involution. At each archimedean place
represent \(z\) by the diagonal with entries \(z,\sigma z,\sigma^2z\)
and \(u\) by the shift
\(\left(\begin{smallmatrix}0&1&0\\0&0&1\\\gamma&0&0\end{smallmatrix}\right)\).
The shift is unitary, so \(\tau\) is conjugate transpose.

Let \(U\) be the \(F\)-group defined by \(\tau(g)g=1\) and let
\(G\) be the subgroup on which the reduced norm \(\Nrd\) is one.
We use \(\Nrd\) and \(\tr\) for the reduced norm and trace,
computed as determinant and trace over a splitting field of \(D\). The norm maps \(U\) into the norm-one torus of \(E/F\), denoted
by \(U(1)\). Over an algebraic closure, \(U\) and \(G\) become \(\mathrm{GL}_3\) and \(\mathrm{SL}_3\), respectively. They are compact at infinity.

\paragraph{The cubic case.}
For \(q=2\) take \(E=\mathbb Q(i)\), \(\ell=109\), \(b=5\)
and \(a=2+i\). Indeed \(109\equiv1\bmod12\), and
\(5^{36}\equiv63\), \(2^{36}\equiv1\bmod109\).
Thus \(5\) is inert in the cubic field \(L\) while \(2\) splits
completely there. At \(2\) the same weighted shift realizes the
identity Hermitian form. An isotropic vector is
\((1+i,2+ci,1)\), with \(c^2=-7\) in \(\mathbb Q_2\)
since \(-7\equiv1\bmod8\). Its norm is \(2+4-7+1=0\).

\subsection{Displacement in edges}\label{sec:distance}

At any nonsplit finite place of \(F\) the algebra \(D\) splits
over the local quadratic field. Indeed the place is away from
\(\ell\), so the cyclic cubic algebra of scalars \(M/E\) is
locally split or unramified. The element \(\gamma=a/\bar a\)
is a unit there since conjugation fixes the valuation.
In the split case the norm is surjective, and in the unramified
case the norm on units is surjective. For an element \(c\) of
norm \(\gamma\), the action of \(M\) by multiplication and of
\(u\) by \(c\sigma\) then realizes \(D\) locally as a matrix algebra.

The involution is adjoint to a nonsingular Hermitian form.
Indeed, composing it with conjugate transpose \(X\mapsto X^*\)
and applying Skolem--Noether gives
\(\tau(X)=H^{-1}X^*H\). Involutivity implies \(H^*=\lambda H\),
where \(\lambda\bar\lambda=1\). Scale \(H\) by a scalar \(z\)
with \(z/\bar z=\lambda\), available by Hilbert's Theorem~90.

This ternary Hermitian form is isotropic. After scaling and
diagonalizing, write it as \(N(x)+b_1N(y)+b_2N(z)\), with \(N\) the local quadratic norm and
\(b_1,b_2\ne0\) in the base field. The first two terms are the reduced norm
on the quaternion algebra with quadratic subfield and parameter \(-b_1\).
Over a nonarchimedean local field this represents every nonzero scalar
\cite[Lemma~13.4.9]{Voight}, in particular \(-b_2\). Set \(z=1\).
Splitting off a hyperbolic plane leaves a line.
Scaling the form to give the line norm one and rescaling one
isotropic vector gives the antidiagonal Gram matrix \(J\) with
entries one.

Use this basis at \(v\). Normalize \(\nu=v_w\) by
\(\nu(\varpi_w)=1\) for a uniformizer \(\varpi_w\) of \(E_w\).
Ramification gives \(\nu|_{F_v}=2v_v\) for the normalized valuation
\(v_v\), and the residue field at \(w\) still has order \(q\).
The Bruhat--Tits tree \(T\) of \(G(F_v)\) is \((q+1)\)-regular.
Write \(d_T\) for distance in edges. Label the consecutive vertices
of the standard apartment by \(m\in\mathbb Z\). The point at \(m\) is translated by the following diagonal element, for \(t\in E_w^\times\).
\[
 a(t)=\operatorname{diag}(t,\bar t/t,\bar t^{-1}),
 \qquad a(t)\cdot m=m-2\nu(t).
\]

In the coordinates of Stulemeijer \cite{Stulemeijer}, with valuation
\(\omega\), vertex \(m\) lies at \(m\omega(\varpi_w)\) and the translation is
\(-2\omega(t)\). For odd residue characteristic use
Definitions~6.1--6.3, Remark~6.5, Lemma~6.21 and Remark~6.22.
In residue characteristic two use Definitions~7.5--7.7, Remark~7.9,
Lemma~7.36 and Remark~7.37. The even radii in Lemma~7.36 still
include the intervening vertices, with spacing \(\omega(\varpi_w)\).
Thus \(a(\varpi_w)\) moves two edges along this apartment and a
base-field uniformizer gives four. In particular \(a(1+i)\) moves
two edges in the cubic example. The full stabilizer \(P_m\) of \(m\)
in \(G(F_v)\) is compact open. In both point-stabilizer formulas
the three diagonal valuation bounds are zero. The dyadic shifts
affect only off-diagonal entries.

Every segment lies in a translate of this apartment
\cite[Theorem~7.4.18(i) and Proposition~7.4.20(i),(iii)]{BT}.
The coordinate identifications are by even translations and
reflections about vertices \cite[Definition~3.1 and Remark~3.2]{Stulemeijer}.
Hence \(G(F_v)\) preserves parity. The matrix interchanging the outer
coordinates and negating the middle one reflects about zero.
Composing it with \(a(\varpi_w^{-m})\) gives reflection about \(m\).
We can therefore match any two ordered segments of the same length
and initial parity by moving each into the apartment. In particular
there is one vertex orbit per type and each vertex stabilizer is
transitive on each sphere about its vertex.

We need only a finite segment to bound the determinant. Given
\(g\in G(F_v)\) and a vertex \(x\), conjugate so that \(x,gx\)
are standard apartment vertices. This preserves the reduced norm.
Write \(r=d_T(x,gx)\) and
let \(m\) be the coordinate of \(x\). Because \(r\) is even, some
\(a(t)\) takes \(x\) to \(gx\), with \(|\nu(t)|=r/2\).
Write \(g=a(t)k\) with \(k\in P_m\). Both \(k\) and \(k^{-1}\)
have integral diagonal entries. Hence the traces of \(a(t)k\) and
\(k^{-1}a(t)^{-1}\) each have valuation at least \(-r/2\).
Expanding in dimension three with determinant one gives
\begin{equation}\label{eq:edge}
 \Nrd(g-1)=\tr g-\tr(g^{-1}),\qquad
 \nu\bigl(\Nrd(g-1)\bigr)\ge -\tfrac12 d_T(x,gx).
\end{equation}
We set \(\nu(0)=+\infty\). The estimate includes elements fixing a vertex.

\subsection{Congruence, order and girth}\label{sec:levels}

We specify an order to make the level choices concrete, following
\cite[Lemma~7.3]{Double}. With \(e_1=\bar a u\) and
\(e_2=\bar a u^2\), put
\[
 \mathcal A=\mathcal O_M\oplus\mathcal O_M e_1\oplus\mathcal O_M e_2 .
\]
Indeed \(e_1^2=\bar a e_2\), \(e_2^2=a e_1\),
\(e_1e_2=e_2e_1=a\bar a\), and \(e_i z=\sigma^i(z)e_i\)
for \(z\in M\). The involution exchanges \(e_1,e_2\)
and preserves \(\mathcal O_M\). Thus \(\mathcal A\) is a
\(\tau\)-stable order. At each finite place away from \(v\)
we take the intersection of the local unit group of \(\mathcal A\)
with \(U\), then intersect this compact open subgroup with \(G\).
Order elements satisfy monic integral equations, so their
eigenvalues are integral. In particular \(\Nrd(g-1)\) is
integral away from \(w\) for elements at these levels.

By Chebotarev choose \(\mathfrak a\ne v,b\) splitting completely
in \(M/F\) and prime to \(2a\bar a\). Put \(Q=N_F\mathfrak a\) and
\(O=\mathcal O_{F_{\mathfrak a}}\).
In the cubic example one may take \(\mathfrak a=(17)\), since
\(17\equiv1\bmod 4\) and \(17^{36}\equiv1\bmod109\).
At each prime of \(E\) over \(\mathfrak a\) the order becomes
the full matrix order. Indeed, \(\mathcal O_M\) supplies diagonal
idempotents and the shift has unit weights. Pairing conjugate
embeddings, the involution exchanges the factors by transposition,
so the initial \(U\)-level consists of \((A,A^{-t})\) with
\(A\in\mathrm{GL}_3(O)\).
At depth \(j\ge1\) impose \(A\equiv I\bmod\mathfrak a^j\).
Write \(K_j^v\) for the resulting product in \(U\) away from \(v\)
and infinity, with \(j=0\) for the initial level. Intersecting with
\(G\) imposes \(\det A=1\) at \(\mathfrak a\). Put
\[
 \Gamma_j=\{g\in G(F):g^{v,\infty}\in K_j^v\}\ \subset G(F_v),
\]
where \(g^{v,\infty}\) denotes the tuple of finite components outside
\(v\). The congruence is to the identity itself, including on scalars.

Write \(\Adele_F\) for the adeles of \(F\). For \(J=U,G\) the quotient
\(J(F)\backslash J(\Adele_F)\)
is compact by \cite[Theorem~5.6(ii)]{BorelAdeles}. Indeed the groups
are connected and reductive. Their compact connected real groups
contain no nonidentity unipotents and have trivial image under a
real algebraic character. Real points are Zariski dense, so there
are no nontrivial \(F\)-characters.

On the right impose the product \(C_j\) of all real groups with the
away level \(K_j^v\cap J(\Adele_F^{v,\infty})\), where the superscript
omits \(v\) and infinity. Each \(J(F_v)\)-orbit in this double quotient
has open preimage \(J(F)g(J(F_v)\times C_j)\) in the adeles. Hence each
orbit is also closed and compact. The orbit map is open by the same
argument with an open subset of \(J(F_v)\). For \(G\) the identity
orbit is therefore \(\Gamma_j\backslash G(F_v)\). The lattice is
discrete since any compact subset at \(v\), times the compact
complementary factors, meets the closed discrete set of rational
points in a finite set. Open vertex stabilizers and the two types give finitely many
\(\Gamma_j\)-orbits of vertices.

For \(j\ge1\) reduction at \(\mathfrak a\) gives
\begin{equation}\label{eq:index}
 [\Gamma_0:\Gamma_j]\le
 |\mathrm{SL}_3(O/\mathfrak a^j)|=Q^{8j}(1-Q^{-2})(1-Q^{-3})\le Q^{8j}.
\end{equation}
Indeed at depth one count ordered bases and divide by \(Q-1\).
Each further reduction is onto by lifting and scaling a row to correct
the determinant. Its kernel is the eight-dimensional trace-zero space
over the residue field. We require only an upper bound on the global image.

For \(1\ne g\in\Gamma_j\), division makes \(\delta=\Nrd(g-1)\)
nonzero, even for a scalar \(g\). Both \(A-I\) and \(A^{-t}-I\)
have entries in \(\mathfrak a^j O\). Thus each of the two primes
over \(\mathfrak a\) contributes at least \(Q^{3j}\) to the absolute
norm. These contributions come from distinct prime ideals, even
though there is only one matrix coordinate in \eqref{eq:index}.
Indeed \(\bar\delta=\Nrd(g^{-1}-1)=-\delta\) since \(\Nrd(g)=1\)
and the degree is odd. The residue norm at \(w\) is \(q\). At each
complex embedding \(g\) is conjugate to a unitary matrix, so
\(|\delta|\le 2^3\). With \(h=[F:\mathbb Q]\), the ideal factorization
of \((\delta)\) and \eqref{eq:edge} give, for every vertex \(x\),
\begin{align}
 Q^{6j}q^{-d_T(x,gx)/2}
 &\le |N_{E/\mathbb Q}(\delta)|\le64^h,\notag\\
 d_T(x,gx)&\ge 12j\log_q Q-2h\log_q64.\label{eq:length}
\end{align}

Use the full tail of positive integers \(j\) satisfying
\(Q^{6j}>64^h q\), so the last bound exceeds two.
The action is then free on vertices. Parity excludes inversions
and loops, and identifying two distinct neighbors would give a
displacement of two. Hence the projection is locally bijective. Thus \(X_j=\Gamma_j\backslash T\)
is finite, simple, connected, bipartite and \((q+1)\)-regular, with
covering tree \(T\). A cycle lifts to a nonbacktracking path from
\(x\) to \(gx\) for some \(1\ne g\in\Gamma_j\), hence has length at
least the right side of \eqref{eq:length}. This tends to infinity, forcing
\(n_j=|V(X_j)|\to\infty\) by the path count in the introduction.
Each of the \(n_0\) initial vertex orbits splits into at most
\([\Gamma_0:\Gamma_j]\) orbits, so \(n_j\le n_0Q^{8j}\) by
\eqref{eq:index}. With the data fixed for each \(q\),
\begin{equation}\label{eq:parent}
 \operatorname{girth}(X_j)\ge
 \tfrac32\log_q n_j-\tfrac32\log_q n_0-2h\log_q64
 =\tfrac32\log_q n_j-O_q(1).
\end{equation}

\section{The Ramanujan bound at a ramified rational prime}\label{sec:exact}

Take \(F=\mathbb Q\), \(v=p\), \(q=p\) and \(E\) imaginary quadratic
ramified at \(p\). We prove Theorem~\ref{thm:cubic} on the graphs
\(X_j\) of \eqref{eq:parent} at every depth \(j\ge1\) with
\(Q^{6j}>64p\).
We first identify both vertex spaces inside the automorphic spectrum
of \(U\). Section~\ref{sec:transfer} proves temperedness at \(p\) for the
noncharacters needed there, including at \(p=2\). Section~\ref{sec:hecke}
bounds the two off-diagonal blocks of adjacency.

\subsection{The full unitary group and the chosen quotient}

Put \(H=U(\mathbb Q_p)\) and \(S=G(\mathbb Q_p)\).
The determinant has the section
\(z\mapsto c(z)=\operatorname{diag}(1,z,1)\) for \(z\bar z=1\)
in the antidiagonal basis. Its compact image fixes the standard
apartment pointwise under the following action. In the apartment
model of \cite[Definition~3.1]{Stulemeijer}, let \([s,x]\) denote
the point at coordinate \(x\) in the apartment translated by \(s\in S\).
Put
\[
 c(z)[s,x]=[c(z)s c(z)^{-1},x].
\]
Conjugation by \(c(z)\) preserves the point-stabilizer inequalities
because \(z\) is a unit. Also \(c(z)\) centralizes the diagonal and
antidiagonal representatives in \cite[\S\S6--7]{Stulemeijer}.
The equivalence relation defining the tree is therefore preserved.
This gives the action of \(H=S\rtimes c(U(1)(\mathbb Q_p))\) extending
that of \(S\). It preserves parity. The full stabilizers \(K_i\) in \(H\)
of the standard vertices \(o_i\) at \(m=i\), \(i=0,1\), are the
products of \(P_i\) with the compact determinant section. They are
compact open by the topological semidirect product decomposition.
In particular \(H=SK_i\). The vertex sets of \(X_j\) are
\[
 V_i(X_j)=\Gamma_j\backslash S/(S\cap K_i)
          \simeq\Gamma_j\backslash H/K_i,\qquad i=0,1.
\]
Each \(K_i\) acts transitively on the neighbors of \(o_i\), so
\([K_i:K_0\cap K_1]=p+1\) for both \(i\).

Let \(\Lambda_j=\{u\in U(\mathbb Q):u^{p,\infty}\in K_j^p\}\).
For \(u\in\Lambda_j\) both \(u\) and \(u^{-1}\) are integral away
from \(w\), so \(z=\Nrd(u)\) is a unit there. At \(w\), conjugation
preserves the valuation and \(z\bar z=1\), giving \(2\nu(z)=0\).
Thus \(z\) is an integral unit. At the two primes above
\(\mathfrak a\) the determinants of \(A\) and \(A^{-t}\) are
both congruent to one at depth \(j\). If \(z\ne1\), then
\[
 Q^{2j}\le |N_{E/\mathbb Q}(z-1)|=|z-1|^2\le4,
\]
contradicting \(Q^{6j}>64p\) on the same tail used for
\eqref{eq:parent}. Thus \(z=1\). Since the away level for \(G\)
was obtained by intersection, \(\Lambda_j=\Gamma_j\) there.
This also identifies our graph with the full unitary quotient
in \cite[Definition~3.1.1]{DMZ}. Indeed \(U\) and its derived
group \(G\) have the same reduced building via their common
adjoint group. The determinant section centralizes the diagonal split torus,
hence preserves its apartment and commutes with a nonzero translation.
It acts there by translations, necessarily trivial by compactness.
Thus the induced action agrees with the one defined above.

In \(U(\mathbb Q)\backslash U(\Adele_\mathbb Q)\), take right
invariants by \(U(\mathbb R)K_j^p\). As in Section~\ref{sec:levels},
the identity orbit of \(H\) in the resulting double quotient is open
and closed with stabilizer \(\Lambda_j\). It has positive measure, and its invariant
measure is the quotient Haar measure up to a scalar. Extension by zero therefore
embeds
\[
 L^2(\Gamma_j\backslash H)\ \lhook\joinrel\longrightarrow\
 L^2\bigl(U(\mathbb Q)\backslash U(\Adele_\mathbb Q)\bigr)^{U(\mathbb R)K_j^p}
\]
as a closed \(H\)-subrepresentation after rescaling the measure.
The automorphic spectrum is discrete since the adelic quotient
is compact.
By the restricted tensor product theorem the space on the right
is a Hilbert direct sum of copies of \(\pi_p\) for automorphic
\(\pi\) on \(U\) with trivial real factor and the indicated away
invariants. We can bound operators on the identity orbit by working
in this sum, with no restriction on the multiplicities. This avoids
extending representations from \(S\) or assuming there is only one
adelic orbit.

\subsection{Excluding the exceptional packets}\label{sec:transfer}

First separate the global characters. By the discussion after
\cite[Theorem~2.3]{Ludwig}, each factors through the reduced norm
and is trivial on \(S\).

Now let \(\pi\) contribute to this sum, with \(\dim\pi>1\).
We need only those with
\(\pi_p^{K_i}\ne0\) for at least one \(i\), since we will project
onto the two vertex spaces. Put \(U'=U_3(E,I)\), the definite matrix group.
The groups \(U\) and \(U'\) are definite inner forms of the same
quasi-split unitary group. Indeed, over an algebraic closure,
projection to one factor over \(E\) identifies each group with
\(\mathrm{GL}_3\). By Skolem--Noether the descent action is inner
apart from the field action and, when the two factors interchange,
inverse transpose. The outer actions therefore agree.
At every nonsplit finite place the groups
are isomorphic by the local
argument of Section~\ref{sec:distance}. The set \(B\) of places
where they differ consists of the split finite places where the algebra
is division. At each such place projection to one factor identifies the source
with the units of a local division algebra and \(U'\) with
\(\mathrm{GL}_3\). Thus \(b\in B\) and \(p\notin B\).

\paragraph{The dyadic component.}
We record why the representations used here lie in the range
of the classical multiplicity-one argument for the quasi-split
group described by Chan and Flicker \cite[Remark (ii) on p.~1250 and Theorem~D.9]{ChanFlicker}
and Marshall \cite[Remark, p.~904]{Marshall}.
It suffices there that each dyadic packet contain a constituent
of a representation induced from a proper parabolic subgroup.
Here the local component itself is such a constituent.

For odd \(p\), the place \(2\) splits in \(E\) and is away
from the level prime. The cubic scalar algebra there is unramified
or split and \(a,\bar a\) are units. In each factor the order is a
full matrix order, as seen after unramified splitting by using the
diagonal idempotents and the shift. Thus the local group is
\(\mathrm{GL}_3(\mathbb Q_2)\) and the level is conjugate to
\(\mathrm{GL}_3(\mathbb Z_2)\). By the Satake isomorphism the
spherical representation is a constituent of an unramified
principal series.

For \(p=2\), suppose instead that \(\pi_p\) were supercuspidal.
Since the center is compact, its matrix coefficients have compact
support \cite[Theorems~5.1.2 and~5.2.1]{Casselman}.
Fix a \(K_i\)-fixed unit vector \(y\). For \(x\in\pi_p^{K_i}\)
the function \(f_x(gK_i)=\langle\pi_p(g)x,y\rangle\)
is finitely supported and radial by sphere transitivity.
Summing \(f_x\) over the vertices at distance two from its argument
gives \(f_{x'}\), with
\[
 x'=\sum_{aK_i:\,d_T(o_i,ao_i)=2}\pi_p(a)x\in\pi_p^{K_i}.
\]
Starting with \(f_y\ne0\), each iteration increases the outer
support radius by exactly two, since a vertex two steps farther
out has just one vertex of the old outer sphere at distance two.
The iterates are linearly independent, contradicting
admissibility, which gives \(\dim\pi_p^{K_i}<\infty\). Thus \(\pi_p\) is a constituent of
proper parabolic induction by \cite[Theorem~5.1.2]{Casselman}.

\paragraph{Transfer to the matrix group.}
At \(2\) both inner forms are identified with the quasi-split
group. Thus in the stable packet comparison of
\cite[Section~2]{Ludwig}, the corresponding quasi-split packet
contains the dyadic component just exhibited. This verifies the
dyadic hypothesis of \cite[Theorem~D.9]{ChanFlicker} for each
discrete member, even if the fixed vector occurs in a different
member of the packet.
Ludwig's classical transfer \cite[Theorem~2.3]{Ludwig} supplies an
automorphic representation \(\pi'\) on \(U'\) with
\[
 \pi'_r\simeq
 \begin{cases}
   \mathrm{JL}(\pi_r), & r\in B,\\
   \pi_r, & r\notin B .
 \end{cases}
\]
In particular \(\pi'_\infty\) is trivial and \(\pi'_p\simeq\pi_p\).
The dimension test in this transfer is global. We need only
occurrence, independently of multiplicity.

We spell out the level convention for the matrix group.
In the notation preceding \cite[Definition~7.1]{EFMP}, choose a
product \(K'\le K\) of finite index in the reference compact for which
\((\pi')^{K'}\ne0\). This can be done for each \(\pi'\) separately.
Take the full real compact and the reference compact at almost every
finite place, where the local representation has a fixed vector.
At the remaining places intersect the reference compact with
the open stabilizer of a nonzero smooth vector.

The compact identifications at odd primes in \cite[\S7]{EFMP}
can be made directly for the identity form. At any odd prime \(r\),
take \(u,v\in\mathbb Z_r\) with \(u^2+v^2=-1\). Modulo \(r\)
the sets \(\{x^2:x\in\mathbb F_r\}\) and \(\{-1-y^2:y\in\mathbb F_r\}\) each have cardinality \((r+1)/2\), so they intersect. One partial derivative
is a unit and Hensel's lemma applies. The matrix with columns
\[
 (u,v,1)^t,\qquad (-v,u,0)^t,\qquad (u,v,-1)^t/2
\]
has determinant one and Gram matrix \(-J\), with \(J\) the
antidiagonal matrix of ones. Thus it identifies the definite and quasi-split
matrix groups and their integral compact subgroups, since the forms \(J,-J\)
define the same group. No such integral identification at \(2\)
is required.

\paragraph{The split division place.}

The group \(U(\mathbb Q_b)\) is compact modulo center since it is the
multiplicative group of a degree-three local division algebra.
The unitary representation \(\pi_b\) is therefore square-integrable
modulo center, even if this particular local factor is a character.
Here \(\mathrm{JL}\) is the inverse of the local correspondence in
\cite[Theorem~2.2 and following paragraph]{Badulescu}, with \(n=1\)
and division degree three. It preserves the central character and
carries \(\pi_b\) to a unitary discrete series modulo center of
\(\mathrm{GL}_3(\mathbb Q_b)\). For example, if \(\pi_b\) is
trivial, its image is the Steinberg representation
\cite[\S6, before Theorem~6.1]{Badulescu}.
With the full maximal-order units at \(b\), a fixed
vector there forces the whole irreducible local factor to be fixed,
by normality. The quotient by those units is cyclic by valuation,
so the local factor is then a character.
In all cases \(\pi'_b\) is tempered. It cannot be a character, since the
split group modulo center has infinite volume.

There are now two exclusions. First, \(\pi'\) cannot be one-dimensional.
Second, in the terminology of \cite[Definition~7.12(3)--(4)]{EFMP}
the local packet at a split place consists solely of the non-tempered
member \(\pi^n\). Membership in their global A-packet requires
membership locally at \emph{every} place, including \(b\).
The additional condition at almost all places restricts the choice
of members and gives no exception at \(b\). Hence \(\pi'\) belongs
to no such packet. By \cite[Definition~7.1 and
Theorem~7.2]{EFMP}, the remaining alternative is temperedness at
every finite prime. In its proof \cite[p.~98]{EFMP} only existence
of a cohomological quasi-split representative with the prescribed
finite components is needed here. The choice within the real
packet does not affect the finite components. In particular
\(\pi_p\) is tempered, including when \(p=2\).

\subsection{From temperedness to adjacency}\label{sec:hecke}

\begin{proof}[Conclusion of the proof of Theorem~\ref{thm:cubic}]
Normalize Haar measure on \(H\) by \(\operatorname{vol}(K_0)=1\).
The equal indices at the standard edge give
\(\operatorname{vol}(K_1)=1\).
The group \(H\) is unimodular, as a reductive local group.
Write \(\mathcal H_i\) for the
\(K_i\)-fixed subspace of \(L^2(\Gamma_j\backslash H)\).
It identifies isometrically with functions on the type-\(i\)
vertices of \(X_j\) with counting measure. Indeed each vertex has mass
\[
 \frac{\operatorname{vol}(K_i)}
 {|\Gamma_j\cap gK_i g^{-1}|}=1
\]
by freeness, using counting measure on \(\Gamma_j\).

For a unitary representation \(R\) put
\(\Pi_i=R(\ind_{K_i})=\int_{K_i}R(h)\,dh\), the orthogonal
projection onto its \(K_i\)-fixed vectors. On functions use
\(R(h)f(g)=f(gh)\). On the external sum
\(\mathcal H_0\oplus\mathcal H_1\) the adjacency block from
type \(1-i\) to type \(i\) is the restriction of
\[
 (p+1)\Pi_i\Pi_{1-i}
   =R\bigl((p+1)\ind_{K_i}*\ind_{K_{1-i}}\bigr).
\]
Indeed, for a function fixed by \(K_{1-i}\), averaging over
\(K_i\) at \(g\) averages its values at the neighbors of \(go_i\).
The \(p+1\) cosets of the edge stabilizer have equal measure
and the quotient map is locally bijective.

In the right regular representation on \(L^2(H)\) the same
operator acts as the corresponding block on the tree, and vanishes
on the orthogonal complement of the source fixed space. Orient the
tree toward an end. Pullback by the parent map has norm \(\sqrt p\)
because every vertex has \(p\) children. Adding the adjoint gives
tree adjacency, of norm at most \(2\sqrt p\). Each block therefore
has norm at most \(2\sqrt p\). Tempered representations are weakly
contained in the regular representation, so the same norm bound
holds for this convolution operator on every contributing
noncharacter with a vertex-fixed vector. On the other noncharacters
both vertex projections vanish.

A global character averages to zero under \(K_i\) or restricts to
a constant on the corresponding part of the identity orbit, since
it is trivial on \(S\) and \(H=SK_i\). A mean-zero function on that
part, extended by zero to the adelic quotient, is therefore
orthogonal to every character. Indeed we may first project the
character to \(K_i\)-invariants in the inner product.
Thus each adjacency block on mean-zero functions has norm at most
\(2\sqrt p\). Summing the squared norms of the two outputs gives
the same bound for adjacency on the orthogonal complement of the
part indicators. This proves the closed spectral bound on the same
graphs in \eqref{eq:parent}, including the cubic case \(p=2\).
\end{proof}

\section{All degrees and the uniform margin}\label{sec:degrees}

\begin{proof}[Proof of Theorem~\ref{thm:all}]
Set \(x=d-1\). Choose a prime power \(q\ge x\) depending only on \(x\).
The graph input here is Section~\ref{sec:arithmetic} alone.
In every finite \(r\)-regular bipartite graph with \(r>0\), counting
edges gives equally large parts. For a set \(S\) on one side, counting the
edges incident with \(S\) gives \(r|S|\le r|N(S)|\). Hall's theorem
gives a perfect matching. Removing it and iterating partitions the
edges into perfect matchings. In each \(X_j\) from
\eqref{eq:parent}, retain \(d\) matchings and take any connected
component \(Y_j\). It is simple, bipartite and \(d\)-regular.
If \(q=x\), then \(Y_j=X_j\) by connectedness of the parent.
For \(q>x\) the proof works even if the retained factor is disconnected.
Writing \(m_j=|V(Y_j)|\le n_j\), we have
\[
 \operatorname{girth}(Y_j)\ge \operatorname{girth}(X_j)
 \ge \tfrac32\log_q n_j-O_q(1)
 \ge \underbrace{\tfrac32\frac{\log x}{\log q}}_{c(x,q)}
       \log_x m_j-O_d(1).
\]
Every component contains a cycle since \(d\ge3\). Thus
\(m_j\ge\operatorname{girth}(Y_j)\to\infty\) for any choice of components.
The additive loss depends only on \(d\) because we fix \(q\) and
all the arithmetic data before varying \(j\).

It suffices that \(q^{23}<x^{25}\), equivalently \(c(x,q)>69/50\).
For \(2\le x\le25\) use the following pairs.\par\nopagebreak[4]
\begingroup\centering\medskip
\setlength{\tabcolsep}{6pt}
\begin{tabular}{@{}crrrrrrrrrrrr@{}}
\toprule
 \(x\)&2&3&4&5&6&7&8&9&10&11&12&13\\
 \(q\)&2&3&4&5&7&7&8&9&11&11&13&13\\
\midrule
 \(x\)&14&15&16&17&18&19&20&21&22&23&24&25\\
 \(q\)&16&16&16&17&19&19&23&23&23&23&25&25\\
\bottomrule
\end{tabular}
\par\medskip\endgroup\noindent
Direct integer powers verify the inequality. For each \(q\)
only the least \(x\) matters, so the seven nontrivial tests occur
at
\[
 (x,q)=(6,7),(10,11),(12,13),(14,16),(18,19),(20,23),(24,25).
\]
For \(x>25\) choose a prime \(x<q<6x/5\) by Nagura
\cite[Theorem, p.~180, \(n=5\)]{Nagura}. Since \(6^{23}<25^2\,5^{23}\), we have
\(q^{23}<x^{23}(6/5)^{23}<x^{25}\) here too.
\end{proof}

\paragraph{The smallest coefficient in this argument.}
For these choices the least value of \(c(x,q)\) is
\(3\log 6/(2\log 7)\), attained at \(d=7\).
Indeed \(6^{150}<7^{139}\), whereas \(x^{150}>q^{139}\)
for the other columns. For \(x>25\) the latter inequality
follows from \((6/5)^{139}<25^{11}\).
Thus \(139/100\) separates the degree-seven value from
all the others.

\paragraph{Connectivity after deletion.}
For later use, let \(W\) be the span of the part indicators of a
bipartite graph. The adjacency of any regular factor of degree \(r\)
interchanges the indicators with multiplier \(r\). By symmetry it
preserves \(W^\perp\). If a \(d\)-regular factor with \(d>0\) is
disconnected, its restriction to \(W^\perp\) has eigenvalue \(d\).
Indeed, for a component \(C\) the nonzero \(d\)-eigenvector
\(\ind_C-(|C|/|V|)\ind_V\) is orthogonal to both part indicators
because \(C\) has balanced parts. Here \(V\) is the full vertex set.

\section{Selecting a regular factor}\label{sec:spectrum-adjust}

For a graph \(J\) let \(A_J\) be its adjacency matrix and \(L_J\)
its combinatorial Laplacian. All matrix norms are Euclidean operator
norms. A \(k\)-factor is a spanning \(k\)-regular subgraph.

Removing a \(k\)-factor \(B\) from \(G\) changes the adjacency
matrix by exactly \(k\) in norm, since \(\|A_G-A_{G\setminus B}\|=\|A_B\|=k\).
We compare \(A_B\) with the adjacency of \(G\) scaled to have
row sum \(k\). A suitable choice of \(B\) makes this difference
\(O(\sqrt k)\) in norm under a spectral gap assumption. We first select edges at a slightly higher density than required.
A matrix discrepancy theorem controls all cuts and degrees at once.
The excess density then allows us to meet the degree constraints
exactly by a flow. For related uses of matrix discrepancy
in spectral rounding see Lau and Zhou
\cite[Corollary~1.7 and Theorem~4.19]{LZ}.
Jambulapati, Reis and Tian \cite[Theorem~2]{JRT} preserve weighted
degrees in spectral sparsifiers. Dinitz, Krauthgamer and Wagner \cite[Theorem~1.8]{DKW} find
sparse regular expanding subgraphs in sufficiently dense expanders.
Here the retained edges have weight one, the degree is prescribed
and the estimate is independent of the number of vertices.

\begin{lemma}\label{lem:factor}
Let \(G\) be a finite simple \(D\)-regular bipartite graph with
\(D>0\) and second smallest Laplacian eigenvalue at least \(D/2\).
For each integer \(0\le k\le D\) it has a \(k\)-factor \(B\) with
\[
 \bigl\|A_B-(k/D)A_G\bigr\|\le 96\sqrt{\min(k,D-k)}.
\]
\end{lemma}

\begin{proof}
Passing to the complementary factor negates the matrix difference.
We may thus suppose \(k\le D/2\). For \(k\le36^2\) take any \(k\)
matchings in a decomposition of \(G\). The norm is at most
\(2k\le72\sqrt k\). Otherwise set
\[
 E=12\sqrt k,\qquad \tau=k+3E<2k,\qquad \alpha=\tau/D .
\]

\smallskip
\noindent\emph{Selection.}
For each edge \(e\) write \(b_e\) for a signed incidence vector
and \(M_e=b_e b_e^*\). We have \(\sum_e M_e=L_G\) and
\(M_e^2=2M_e\).
Apply the rank-one discrepancy theorem of Kyng, Luh and Song
\cite[Theorem~1.4]{KLS} to independent Bernoulli variables with
mean \(\alpha\) and these vectors. It gives a spanning subgraph
\(H\) of the selected edges with
\begin{equation}\label{eq:one-step}
 \|L_H-\alpha L_G\|
 \le 4\Bigl\|\sum_e\alpha(1-\alpha)M_e^2\Bigr\|^{1/2}
 \le 8\sqrt{\tau}\le E,
\end{equation}
since \(\|L_G\|\le 2D\). In particular every degree in \(H\)
differs from \(\tau\) by at most \(E\).

\smallskip
\noindent\emph{Correction.}
Let \(L,R\) be the two parts. For \(X\subseteq L\), \(Y\subseteq R\)
put \(U=X\cup Y\), \(\Delta=|X|-|Y|\), \(N=|V(G)|\) and
\(s=|U|(N-|U|)/N\). Write \(\cut_J(U)\) for the number of
edges of \(J\) leaving \(U\), and \(\deg_J(X)\) for the degree
sum on \(X\). We show that
\begin{equation}\label{eq:flow}
 e_H(X,R\setminus Y)\ \ge\ k\Delta ,
\end{equation}
where \(e_H\) counts edges between the indicated sets.
Suppose \(\Delta\ge0\), as otherwise this is automatic.

The centered indicator of \(U\) has squared norm \(s\).
Testing the spectral gap and \eqref{eq:one-step} on it gives
\[
 \cut_G(U)\ge Ds/2,\qquad
 \cut_H(U)\ge\alpha\cut_G(U)-Es.
\]
Assign to each vertex its degree error \(\deg_H(v)-\tau\),
with the sign reversed on \(R\). The sum is zero, by balance of
the two parts and equality of their degree sums. We can bound the
sum on \(U\) using either \(U\) or its complement, so
\[
 \deg_H(X)-\deg_H(Y)\ge
 \tau\Delta-E\min(|U|,N-|U|)\ge\tau\Delta-2Es.
\]
The count of edges from \(X\) to \(R\setminus Y\) minus the
count from \(L\setminus X\) to \(Y\) in \(G\) is
\(D\Delta\), so their sum \(\cut_G(U)\) is at least \(D\Delta\).
In \(H\), adding their sum and difference gives
\[
\begin{aligned}
 2e_H(X,R\setminus Y)
 &=\cut_H(U)+\deg_H(X)-\deg_H(Y)\\
 &\ge(\tau/D)\cut_G(U)+\tau\Delta-3Es\\
 &\ge ((\tau-6E)/D)\cut_G(U)+\tau\Delta\\
 &\ge 2(\tau-3E)\Delta=2k\Delta .
\end{aligned}
\]
Here \(\tau-6E=k-3E>0\).
Give the edges of \(H\) unit capacity from left to right,
and add arcs of capacity \(k\) from a source to every left vertex
and from every right vertex to a sink. By \eqref{eq:flow}, any cut
having \(X,Y\) on the source side has capacity at least
\(k(|L|-|X|)+k\Delta+k|Y|=k|L|\).
An integral maximum flow therefore gives a \(k\)-factor \(B\) of \(H\).

\smallskip
\noindent\emph{Adjacency.}
The off-diagonal block of \(L_H-\alpha L_G\) from \(R\) to \(L\)
has norm at most \(E\). Up to sign this is the biadjacency
difference, whose norm equals \(\|A_H-\alpha A_G\|\).
The maximum degree, hence also the adjacency norm, of \(H\setminus B\) is at most
\(\tau+E-k=4E\). Since \(\|A_G\|=D\), replacing \(\alpha\) by \(k/D\) costs
\(\tau-k=3E\) in norm. The total is at most \(8E=96\sqrt k\).
\end{proof}

For any \(k\)-factor of a simple \(D\)-regular graph, each row
of \(A_B-(k/D)A_G\) has squared norm
\(k(1-k/D)\ge\tfrac12\min(k,D-k)\).
Thus the order of the discrepancy in Lemma~\ref{lem:factor} is sharp.
The lower bound concerns the matrix difference alone. It gives no
lower bound on the spectral error of the complementary factor.

\begin{proof}[Proof of Theorem~\ref{thm:joint}]
Put \(x=d-1\), \(\theta=21/40\) and \(y=x+2x^\theta\).
For sufficiently large \(x\), Baker--Harman--Pintz
\cite[Theorem~1]{BHP} gives a prime \(p\in[y-y^\theta,y]\).
Eventually \(4x^\theta\le x\), so \(y\le2x\) and \(y^\theta<2x^\theta\).
Hence \(x<p\le x+2x^\theta\).
Choose this prime once for the fixed degree. Put \(D=p+1\) and
\(k=D-d=p-x\), so \(0<k\le2x^\theta\le x/2<D/2\).

For each Ramanujan graph \(G\) in the prime sequence of Theorem~\ref{thm:cubic},
the second smallest Laplacian eigenvalue is at least
\(D-2\sqrt{D-1}\ge D/2\) for \(D\ge15\).
Apply Lemma~\ref{lem:factor} separately in each \(G\).
The complement
\(G\setminus B\) is spanning and \(d\)-regular. Both factors decompose
into perfect matchings, so together they give a decomposition of \(G\).
On the common invariant subspace \(W^\perp\) of
Section~\ref{sec:degrees} the remaining adjacency
\((d/D)A_G-(A_B-(k/D)A_G)\) has norm at most
\[
 \frac dD\,2\sqrt{D-1}+96\sqrt k
 \le 2\sqrt{d-1}+96\sqrt2\,d^{21/80}.
\]
Here \((D-1)/D^2\) decreases for \(D\ge2\).
The bound is less than \(d\) for all sufficiently large \(d\), so
the complement is connected by the component argument
as in Section~\ref{sec:degrees}. The two eigenvalues on
\(W\) are \(\pm d\). We may take \(C=96\sqrt2\).

The complement has all \(n_j\) vertices of its parent, so its order
tends to infinity. Its girth cannot decrease. Since
\(p/x=1+O(x^{-19/40})\), the converted coefficient
\(c(x,p)=(3/2)\log x/\log p\) tends to \(3/2\) as \(d\) grows.
It therefore exceeds \(69/50\) for all sufficiently large fixed \(d\).
The additive girth loss may depend on \(d\). In the combined
matching decomposition above, keeping the complement of \(B\)
and taking its single component realizes Theorem~\ref{thm:all}.
This proves both estimates on the same sequence.
\end{proof}

\subsection{A cyclic order of the matchings}

Frieze and Molloy \cite{FriezeMolloy} studied splitting an expander
into expanding spanning subgraphs. We require exact degrees and
control overlapping unions of the pieces.
Lemma~\ref{lem:factor} selects one factor at a time. A stronger gap
condition lets us choose a single decomposition and control every
cyclic interval of matchings.

This choice of the decomposition matters. For example, on two
copies of \(\mathbb F_2^m\) the translation matchings
\(x\mapsto x+t\) decompose the complete bipartite graph.
Any \(k\le m\) translation labels with \(k>0\) lie in an affine
hyperplane. A nontrivial character constant on this hyperplane
is a mean-zero vector on either part. Indeed, use the function
\(x\mapsto(-1)^{\ell(x)}\) for a nonzero linear form \(\ell\)
constant on the hyperplane. The corresponding
biadjacency operator for the \(k\) matchings sends this character
to itself or its negative, multiplied by \(k\). The complete
biadjacency matrix kills it, so every such choice has discrepancy
at least \(k\).

\begin{theorem}\label{thm:interval}
Let \(G\) be a finite simple bipartite \(D\)-regular graph with \(D>0\)
and \(\lambda_2(L_G)\ge 3D/4\), where \(\lambda_2\) denotes the second
smallest Laplacian eigenvalue. There is a cyclically ordered decomposition
of \(G\) into \(D\) perfect matchings such that for every integer
\(0\le k\le D\) and every union \(B\) of \(k\) consecutive matchings,
\[
 \bigl\|A_B-(k/D)A_G\bigr\|\le 18000\sqrt{\min(k,D-k)}.
\]
\end{theorem}

\begin{proof}
For any \(m\)-factor \(H\), write \(T(H)=A_H-(m/D)A_G\).
This matrix is additive on edge-disjoint regular factors. Starting
with \(G\), recursively split each factor of degree \(m\ge 2\) into
factors of degrees \(\lfloor m/2\rfloor\) and \(\lceil m/2\rceil\).
The two children occupy consecutive segments in the resulting order
of the perfect matchings.

Set \(a=384\) and \(M=16a^2\). At the root \(T(G)=0\). For a node
\(H\) with \(m>M\) and \(\|T(H)\|\le a\sqrt m\), the identity
\(L_H=(m/D)L_G-T(H)\) gives, on \(\mathbf 1^\perp\),
\(\lambda_2(L_H)\ge 3m/4-a\sqrt m\ge m/2\). Apply
Lemma~\ref{lem:factor} to \(H\) with \(k=\lfloor m/2\rfloor\).
The bound for the other child follows by complementation in \(H\).
For either child \(J\) of degree \(r\),
\[
 \|T(J)\|
 \le 96\sqrt r+(r/m)a\sqrt m
 \le a\sqrt r,
\]
since \(r/m\le \lceil m/2\rceil/m\le 9/16\). At nodes of degree
\(m\le M\), use an arbitrary perfect-matching decomposition to split
the node. Every node of the tree satisfies \(\|T(H)\|\le8a\sqrt m\),
using \(\|T(H)\|\le2m\le8a\sqrt m\) when \(m\le M\).

The union of any prefix or suffix of \(k\) leaves of a node has
discrepancy norm at most \(32a\sqrt k\). The empty case is immediate,
and the node bound gives the result for a single leaf. Induct on the
height of the node. A prefix or suffix in one child is covered by
induction. One meeting both children contains one whole child of
degree \(r\) and a prefix or suffix of length \(h\) in the other child.
The child degrees differ by at most one, so \(h\le2r\). Additivity gives
the desired bound because
\[
 8a\sqrt r+32a\sqrt h\le32a\sqrt{r+h},
 \qquad
 \sqrt{r+h}+\sqrt h\le (\sqrt3+\sqrt2)\sqrt r<4\sqrt r.
\]

An interval wrapping around the root cut consists of a suffix and a
prefix of the root. A non-wrapping interval of at least two leaves
consists of a suffix of the left child and a prefix of the right child
of the least common ancestor of its first and last leaves. In either case the sum of the bounds
for the two pieces is at most \(32\sqrt2\,a\sqrt k\). This bound also
holds for a single leaf. The complementary cyclic interval has length
\(D-k\) and the opposite discrepancy matrix. Since
\(32\sqrt2\,a<18000\), the bound follows for \(0<k<D\). For \(k=0\)
and \(k=D\), the discrepancy matrix is zero.
\end{proof}

\paragraph{Application to the large-girth sequences.}
Fix a sufficiently large prime \(p\) and let \(G\) be a graph of order
\(n\) in the sequence of Theorem~\ref{thm:cubic} for \(p\). Its degree
is \(D=p+1\) and \(\lambda_2(L_G)\ge D-2\sqrt p\ge 3D/4\). Choose
one ordering for \(G\) by Theorem~\ref{thm:interval}, independently
of the length or start of the deleted interval. For every integer
\(0\le k\le 2p^{21/40}\), deleting any \(k\) consecutive matchings
leaves a simple bipartite spanning \(d\)-factor \(F\), where
\(d=p+1-k\). On \(W^\perp\), its adjacency has norm at most
\[
 \frac dD\,2\sqrt p+18000\sqrt k
 \le 2\sqrt{d-1}+18000\sqrt2\,p^{21/80} < d
\]
for all sufficiently large \(p\), uniformly over these choices.
Here \((d/D)\sqrt p\le\sqrt{d-1}\) by the monotonicity of
\((t-1)/t^2\) for \(t\ge2\), and \(d\ge p/2\) in this range
for large \(p\). The norm bound implies connectedness by
Section~\ref{sec:degrees}, and the spectral error off \(\pm d\) is
\(O(d^{21/80})\) since \(p^{21/80}\le 2^{21/80}d^{21/80}\). Since deletion preserves the order and
cannot decrease girth, the resulting graph satisfies
\[
 \operatorname{girth}(F)\ge
 \frac32\frac{\log(p-k)}{\log p}\log_{d-1}n-O_p(1).
\]
The coefficient tends to \(3/2\) uniformly over this range of \(k\),
so it exceeds \(69/50\) for sufficiently large \(p\). At each fixed
\(p\), the graphs resulting from these choices at every order in the
parent sequence have a shared additive girth bound. The ordering can
vary with the parent graph.

\section{A cubic family on two copies of a matrix group}\label{sec:example}

We give a concrete instance of Theorem~\ref{thm:cubic}. The two matrices below specify all neighbors at any given level.
The proof first finds the six moves of length two on the tree.
They determine the three neighbors on the opposite side. We then
show that the reductions give the full matrix group at each level.

\begin{theorem}\label{thm:example}
Put \(S_j=\mathrm{SL}_3(\mathbb Z/17^j\mathbb Z)\), \(j\ge1\).
There are compatible matrices \(A_j,B_j\in S_j\), given below,
such that joining each \(x\) in one copy of \(S_j\) to
\(x,xA_j,xA_jB_j\) in a second copy gives a connected simple
cubic Ramanujan graph. Its order and girth satisfy
\[
 n_j=2\cdot17^{8j}(1-17^{-2})(1-17^{-3}),\qquad
 g_j\ge12j\log_2 17-12 .
\]
At \(j=1\) the order is \(13\,900\,409\,856\) and the girth is \(46\).
\end{theorem}

\subsection{Two local choices}

Use \(E=\mathbb Q(i)\), \(\ell=109\), \(a=2+i\) and
\(\mathfrak a=(17)\) from Section~\ref{sec:arithmetic}.
We change the initial compact only at \(109\).
Write \(\zeta=\zeta_{109}\), let \(H\) be the cubes in
\(\mathbb F_{109}^{\times}\), and put
\[
 \eta_r=\sum_{t\in 5^rH}\zeta^t \quad (r\in\mathbb Z/3\mathbb Z).
\]
These are in the real cubic field \(L\).
Use \(\sigma(\eta_r)=\eta_{r+1}\).
In the basis \((\eta_0,\eta_1,\eta_2)\), the three products
\(\eta_0\eta_r\), in order, have coordinate rows
\begin{equation}\label{eq:mult}
 \begin{pmatrix}
 -25&-26&-22\\
 10&14&12\\
 14&12&10
 \end{pmatrix}.
\end{equation}
Indeed \(1=-\sum_r\eta_r\), so entry \((r,s)\) is the
number of \(t\in H\) with \(5^s-t\in5^rH\), minus the number
with \(-t\in5^rH\). The other products follow by cycling indices.
The trace Gram matrix has diagonal \(73\) and off-diagonal \(-36\),
hence determinant \(109^2\), verifying independence. These periods form an integral basis of \(L\)
since a larger integral lattice would give field discriminant one,
contrary to ramification at \(109\). We write
\([x,y,z]=x\eta_0+y\eta_1+z\eta_2\).

At \(109\) choose the factor with \(i\equiv33\pmod {109}\).
Here \(\gamma\equiv27\pmod {109}\), so \(\gamma=c^3\)
with \(c\in\mathbb Z_{109}^{\times}\), \(c\equiv3\pmod {109}\),
by Hensel's lemma. On \(L\otimes\mathbb Q_{109}\) the algebra
acts by multiplication for the field elements and by \(c\sigma\)
for \(u\). This is a splitting by simplicity and dimension.
In this factor take the full stabilizer of the \(\mathbb Z_{109}\)-span
of the periods in the general linear group. This gives a compact
open subgroup of \(U(\mathbb Q_{109})\) since the place is split.
It contains the original compact by \eqref{eq:mult} and the unit
shift. In the conjugate factor take \(u=c^{-1}\sigma\).
If \(P,R\) are the two matrices of a unitary element in the
period bases and \(H_0\) is the trace Gram matrix, then
\[
 P^t H_0 R=H_0,\qquad H_0 R H_0^{-1}=P^{-t}.
\]
Indeed the field multiplications are self-adjoint and \(\sigma\)
is orthogonal for the trace pairing. Thus the second lattice is
the trace dual \(H_0^{-1}\mathbb Z_{109}^3\) in period coordinates.
Both elements and inverses have
integral characteristic coefficients at both primes above \(109\). All the integrality arguments of
Sections~\ref{sec:arithmetic} and~\ref{sec:exact} still apply.
Write \(\Gamma,\Gamma(j)\) for the resulting special unitary
lattice and its level-\(17^j\) kernel.

At \(2\) take the identity form \(\langle x,y\rangle=x^*y\) in the shift model.
It is integrally equivalent to \(-J\), where \(J\) is the
antidiagonal matrix of ones. Indeed, for the isotropic vector
\(v=(1+i,2+ci,1)\) of Section~\ref{sec:arithmetic}, now with
\(c^2=-7\), put
\[
 y=\frac{(1,0,1)^t}{2-i},\qquad
 z=\frac{(2-ci,i,-2+ci)^t}{2+i}.
\]
The matrix with columns \(v,z,v/5-y\) has integral entries.
Direct pairing gives \(v^*y=1\), \(y^*y=2/5\),
\(z^*v=z^*y=0\) and \(z^*z=-1\). The Gram matrix is
therefore \(-J\), so the determinant has norm one.

We may now use \(J\), which gives the same unitary group as \(-J\).
Let \(o\) be the type-zero vertex for this basis, and use
\(\nu(1+i)=1\). Its stabilizer has integral matrix entries and
integral inverse. For instance the four corner entries are integral
by the stabilizer bounds at zero. Isotropy of the two outer rows
and columns gives integrality of the other off-diagonal entries
by taking norms. Thus
\begin{equation}\label{eq:exactmove}
 d_T(o,go)=-2\min_{r,s}\nu(g_{rs})\qquad(g\in G(\mathbb Q_2)).
\end{equation}
In fact the stabilizer is transitive on spheres, so after left and
right multiplication by its elements one gets the diagonal \(a(t)\)
of Section~\ref{sec:distance}. Integral changes of basis in either
direction preserve the minimum valuation.

\subsection{The six moves at distance two}

The lattice \(\Gamma\) is torsion-free. A finite-order
element \(h\) of order \(m\) in \(G(\mathbb Q)\) generates the
field \(\mathbb Q(i,h)=\mathbb Q(\zeta_{\mathrm{lcm}(4,m)})\).
Its degree over \(E\) divides \(\dim_E D=9\), since \(D\) is a
vector space over this field. The degree is at most
three by the reduced characteristic polynomial.
For a multiple of four, Euler's totient is either two or divisible by four,
so the degree over \(\mathbb Q\) cannot be six.
Hence \(h\) is scalar and \(h^3=1\) in \(\mathbb Q(i)\),
giving \(h=1\). In particular all vertex stabilizers in the discrete
group \(\Gamma\) are trivial.

Put \(e_0=1\) and use \(e_1,e_2\) from Section~\ref{sec:levels}.
Define \(X=\sum_{r=0}^2 z_r e_r\) by
\[
\begin{aligned}
 z_0&=[39,32,38]+i[-4,2,2],\\
 z_1&=[36,38,35]+i[0,4,-4],\\
 z_2&=[1,-3,2]+i[4,-1,-3].
\end{aligned}
\]
Extend \(\sigma\) by fixing \(u\) and set
\(h_r=\sigma^r(X)/(109(1+i))\).
Writing \(Y=X/109\), the product rules in
Section~\ref{sec:levels} and \eqref{eq:mult} give
\[
 \tau(Y)Y=2,\qquad
 Y\sigma(Y)=i(1+i)\tau(\sigma^2(Y)),\qquad
 (\tr Y,\tr Y^2,\tr Y^3)=(-1,-1+2i,-4+3i).
\]
In these checks, to multiply two terms \(z_re_r,z'_se_s\)
use \(z_r\sigma^r(z'_s)e_re_s\). The reduced trace takes just
the field trace of the \(e_0\)-coefficient, which is the negative
sum of its three coordinates. Newton's identity gives
\(\Nrd(Y)=-2+2i=(1+i)^3\).
Consequently \(h_r\) are special unitary and \(h_0h_1h_2=1\).

Away from \(2,109\) these elements and their inverses are in
the order by construction and unitarity. At \(109\), reducing
in the chosen factor gives \(z_0,z_1,z_2\) with the respective coordinate triples
\[
 (16,98,104),\qquad(36,61,12),\qquad(24,73,12).
\]
The element \(X\) acts modulo \(109\) as
\(z_0+16z_1\sigma+48z_2\sigma^2\), zero on each \(\eta_r\)
by \eqref{eq:mult}. Thus \(h_0\) is integral there, and its
inverse is integral by determinant one. Conjugating by \(\sigma\)
gives the same for \(h_1,h_2\). This proves \(h_r\in\Gamma\).

In the shift model at \(2\), every entry of \(h_r\) has valuation
at least \(-1\), while its trace \(-1/(1+i)\) has valuation
\(-1\). By \eqref{eq:exactmove} the three elements and their inverses all move \(o\) by two. They are distinct by the three
different \(e_0\)-coefficients and the conjugate traces of the
inverses. Freeness thus accounts for all six vertices at distance
two. Moving along even paths now shows that \(h_0,h_1,h_2\)
generate a group transitive on the vertices of type zero.
By freeness that group is \(\Gamma\).

The three vertices \(o,h_0o,h_0h_1o\) are pairwise at distance
two, so they have a common neighbor \(y\).
The vertices \(y,h_0^{-1}y,h_2y\) are distinct and exhaust
the neighbors of \(o\). Thus \(\Gamma\) acts simply transitively
on each type. Label the two types by \(x y\) and \(x o\) for
\(x\in\Gamma\). The neighbors of \(x y\) have labels
\(x,xh_0,xh_0h_1\) on the other side. These labels descend to
\(\Gamma/\Gamma(j)\).

\subsection{The matrices at each level}

Choose \(i\equiv4\) and \((\eta_0,\eta_1,\eta_2)\equiv(4,7,5)\)
modulo \(17\). These values respect \eqref{eq:mult}. They lift
uniquely to the corresponding embedding into \(\mathbb Z_{17}\)
since \(17\) splits completely and the period discriminant is a unit
there. Equivalently lift the simple root \(4\) of
\(t^3+t^2-36t-4\) for \(\eta_0\), then use
\(\eta_1=(22-3\eta_0-\eta_0^2)/4\) and
\(\eta_2=-1-\eta_0-\eta_1\), from \eqref{eq:mult}.
Evaluate \(h_0,h_1\) in the shift model of
Section~\ref{sec:arithmetic} at this embedding, reducing modulo
\(17^j\), to obtain \(A_j,B_j\).
At depth one these are
\[
 A=\begin{pmatrix}7&7&11\\9&1&11\\12&7&2\end{pmatrix},
 \qquad
 B=\begin{pmatrix}1&11&14\\7&2&13\\13&1&7\end{pmatrix}.
\]

Surjectivity also follows from strong approximation as in
Section~\ref{sec:tower-sharp}. We give a direct check for these
matrices. Put
\(T=(A^2B^{-1}A^{-1}B)^{16}\), \(R=ABA^{-2}B^2\)
and \(v=(1,10,16)^t\). Multiplication modulo \(17\) gives
\[
 T-I=v(6,5,5),\qquad RTR^{-1}-I=v(16,1,9),\qquad
 \det(v,Av,Bv)=8.
\]
The two rows are independent and annihilate \(v\). Products and
powers therefore give \(I+v\varphi\) for every row \(\varphi\)
annihilating \(v\). Conjugating gives the same assertion for
\(Av,Bv\). Thus we have all elementary transvections in this
basis, which generate \(S_1\).

For \(r\ne s\) choose a lift from \(\Gamma\) of
\(I+E_{rs}\), where \(E_{rs}\) is the matrix unit. Writing
the lift as \(I+Z\), we have \(17\mid Z^2\). The binomial
formula gives
\[
 (I+Z)^{17^m}\equiv I+17^m E_{rs}\pmod{17^{m+1}}\qquad(m\ge1).
\]
Indeed for the first power all intermediate terms from degree
two on are divisible by \(17^2\) and so is \(Z^{17}\).
The rest follows by induction. Conjugates of the off-diagonal
matrix units span all trace-zero matrices over \(\mathbb F_{17}\),
as conjugation by \(I+E_{sr}\) also supplies the diagonal
differences. This exhausts the successive kernels in
\eqref{eq:index}. Thus \(\Gamma/\Gamma(j)=S_j\) under these maps,
and \eqref{eq:index} gives the stated order. Since \(17^6>128\),
\eqref{eq:length} applies at every positive depth.
The same strict inequality allows the spectral argument of
Section~\ref{sec:exact} at every positive depth. Consider the covering from the original
level-\(17^j\) quotient to this graph. The subgroup inclusion at
\(109\) induces a locally bijective map since both projections
from the tree are covers. An adjacency eigenfunction pulls back
with its eigenvalue, so the original Ramanujan bound passes to
this graph.

\subsection{Girth at the first level}

Suppose a nonidentity \(g\in\Gamma(1)\) moves some vertex by at most
\(44\). Put \(T=\tr(g)\), \(D_0=2^{11}\).
The trace estimate preceding \eqref{eq:edge} gives \(\nu(T)\ge-22\),
so \(D_0T\in\mathbb Z[i]\) by integrality away from \(2\).
The congruence \(g\equiv I\bmod17\) and \(\det g=1\) give
\(T\equiv3\bmod17^2\) at both primes, by expanding
\(\det(I+17V)\) to first order. Also
\(T-\bar T=\Nrd(g-1)\ne0\) is divisible by \(17^3\) there.
Hence, allowing replacement of \(g\) by its inverse, we can write
\[
 D_0 T=x+iy,\qquad x=3D_0+17^2 a',\qquad y=17^3 b',
 \qquad a',b'\in\mathbb Z,\quad b'\ge1.
\]
The bound \(|T|\le3\) forces \(b'=1\).
The polynomial \(P(t)=t^3-Tt^2+\bar Tt-1\) has all roots on
the unit circle with product one, so its discriminant is
nonpositive. Indeed each squared root difference contributes
\(-4\) times the product of the two roots times a squared sine.
Multiplying by \(D_0^4\) gives the test
\[
 (x^2+y^2)^2-8D_0(x^3-3xy^2)+18D_0^2(x^2+y^2)-27D_0^4\le0 .
\]
Write \(F(x)\) for the left side with \(y=4913\).
Since \(F''(x)=4(3(x-2D_0)^2+y^2-3D_0^2)>0\), three tests suffice.
The respective values at \(a'=-32,-31,-30\) are
\[
 22686249388737,\qquad -716692698748,\qquad 27624023603929.
\]
By strict convexity only \(a'=-31\) is possible, giving \(x=-2815\).
At the prime over \(5\) with \(i\equiv2\), this polynomial \(P\)
reduces to \(t^3-2t^2+3t-1\), with simple root \(2\), hence has
a root in \(\mathbb Q_5\).
This is impossible. A nonscalar element in the local division
algebra of degree three generates a cubic field and has irreducible
reduced characteristic polynomial. The element cannot become
scalar locally since it is noncentral globally.
Thus every cycle has length at least \(46\).

For the reverse inequality use the labels \(0,1,2\) for
\(I,A,AB\), respectively. Starting at the identity in the first
copy, multiply on the right by the indicated matrices on odd steps
and by their inverses on even steps. The word
\[
 \mathtt{01201021201202012010101}\,
 \mathtt{21210212020210101021021}
\]
returns to the identity, by multiplication modulo \(17\).
No cyclically consecutive labels agree. This is a nonbacktracking
closed walk of length \(46\), which proves equality and completes the proof of Theorem~\ref{thm:example}.\qed

\subsection{The automorphism group}

This is a bi-Cayley graph, with a group acting freely and
transitively on each part. For the three-label construction over
nonabelian simple groups see Pan and Zhang
\cite[Theorem~1.3]{PanZhang}. Lu and Wang \cite[Theorem~1.1]{LuWang}
give a normality criterion that applies at the first level,
where \(S_1\) is simple since \(\gcd(3,16)=1\) and
\(S_1\simeq\mathrm{PSL}_3(\mathbb F_{17})\).
We give one argument for all levels, including the nonsimple
groups \(S_j\) for \(j>1\).
The symmetry type itself has earlier examples, including the
Foster--Ljubljana graph \cite{Ljubljana}. See Conder and
Poto\v{c}nik \cite[Theorem~6 and \S4.2(a)]{ConderPotocnik}
for infinite families and the classification by type.

\begin{theorem}\label{thm:cubic-symmetry}
At every positive depth the graph of Theorem~\ref{thm:example}
has automorphism group \(S_j\times C_3\), acting regularly on
edges and with the two parts as its vertex orbits.
In particular the graphs are semisymmetric.
\end{theorem}

\begin{proof}
Write \(S=S_j\), \(A=A_j\), \(B=B_j\), \(C=AB\) and
\(D=\{I,A,C\}\). Denote the two copies by subscripts \(L,R\),
so \(x_L\) is adjacent to \((xd)_R\) for \(d\in D\).
The weighted shift represents \(u\) and has cube \(\gamma I\)
and determinant \(\gamma\). Divide it by the cube root of
\(\gamma\) to obtain \(P\in S\) with \(P^3=I\). This root exists
since the unit group has order \(16\cdot17^{j-1}\).
Conjugation \(\rho\) by \(P\) implements \(\sigma\), so
\(\rho(A)=B\), \(\rho(C)=A^{-1}\) and \(\rho(D)=A^{-1}D\).
Hence
\[
 F(x_L)=(\rho(x)A^{-1})_L,\qquad F(x_R)=\rho(x)_R
\]
defines an automorphism. It fixes \(I_R\) and cycles its three
neighbors \(I_L,(A^{-1})_L,(C^{-1})_L\) in that order.
Since \(\rho^3=1\), the cube of \(F\) fixes the right part pointwise
and acts on the left labels by a fixed right translation. It fixes
\(I_L\), so \(F^3=1\).
Together with left translations \(L_s\) by \(s\in S\), it generates
an edge-transitive group \(H=S\rtimes\langle F\rangle\) of order
\(3|S|\), since \(FL_sF^{-1}=L_{\rho(s)}\) and only the identity
translation fixes \(I_R\). In fact \(L_{P^{-1}}F\) centralizes
all translations and has order three, giving \(H\simeq S\times C_3\).

Let \(G\) be the full automorphism group.
By the bounds of Tutte and Goldschmidt
\cite{Tutte,Goldschmidt}, as recalled in
\cite[p.~712]{ConderPotocnik}, every vertex stabilizer of a
connected finite cubic edge-transitive graph has order at most
\(384\). Thus \([G:H]\le 2|S|\cdot384/(3|S|)=256<17^2\).
On the cosets \(G/H\), the upper unitriangular subgroup of \(S\)
has orbits of size \(1\) or \(17\), and cyclic image on each,
since \(17\) divides \(17!\) only once. Its commutator
\([I+E_{12},I+E_{23}]=I+E_{13}\) therefore acts trivially.
By conjugation with signed permutation matrices of determinant
one and taking powers, the kernel of this action on cosets
contains all elementary transvections.
They generate \(S\) by row reduction over the local ring
\(\mathbb Z/17^j\mathbb Z\). Indeed each unimodular column
has a unit entry, and signed swaps and reciprocal scalings
of two rows are products of elementary operations by
\[
 \begin{pmatrix}1&t\\0&1\end{pmatrix}
 \begin{pmatrix}1&0\\-t^{-1}&1\end{pmatrix}
 \begin{pmatrix}1&t\\0&1\end{pmatrix}
 =\begin{pmatrix}0&t\\-t^{-1}&0\end{pmatrix}
 \qquad(t\text{ a unit}).
\]
Consequently every conjugate of \(S\) lies in \(H\), and maps
trivially to \(H/S\) since it is generated by elements of
\(17\)-power order. Thus \(S\) is normal in \(G\).

Any automorphism stabilizing the edge \(\{I_L,I_R\}\) now
acts on the labels of both parts by the same automorphism
\(\beta\) of \(S\), possibly interchanging the parts.
Indeed it conjugates \(L_s\) to \(L_{\beta(s)}\).
It follows that \(\beta(D)=D\) if the parts are preserved,
and \(\beta(D)=D^{-1}\) otherwise.
The kernel of reduction modulo \(17\) is characteristic in \(S\),
being the largest normal \(17\)-subgroup.
It is a \(17\)-group, and every normal \(17\)-subgroup reduces
trivially, since its reduction fixes a nonzero vector by orbit
counting and its fixed space is invariant under
\(\mathrm{SL}_3(\mathbb F_{17})\), which acts transitively on
the nonzero vectors.

It remains to check four possibilities modulo \(17\).
For \(W(X,Y)=X^2Y^{-2}XY\), direct multiplication gives
\(W(A,C)^8=I\), while
\[
\begin{array}{c|ccc}
(X,Y)&(C,A)&(A^{-1},C^{-1})&(C^{-1},A^{-1})\\ \hline
\bigl(W(X,Y)^8\bigr)_{11}&0&10&14 .
\end{array}
\]
Since \(\beta\) descends modulo \(17\), only
\((\beta(A),\beta(C))=(A,C)\) is possible at depth \(j\).
These two labels generate \(S\), and the parts are preserved.
Thus the edge stabilizer is trivial. Edge transitivity of \(H\)
gives \(G=H\).
\end{proof}

\section{Sharpness in the arithmetic towers}\label{sec:tower-sharp}

The coefficient \(3/2\) is sharp for the graphs of
Section~\ref{sec:arithmetic} before any edges are removed.
For the four-variable construction, Double Agent
\cite[\S8 and \S9(2)]{Double} obtains a matching upper bound in one
family using a quaternion subalgebra. Here the division algebra has
degree three. We prescribe the reduced characteristic polynomial and
realize it in the given lattice.

\begin{theorem}\label{thm:tower-sharp}
For every fixed choice of the data in Section~\ref{sec:arithmetic},
\[
 \operatorname{girth}(X_j)=12j\log_q Q+O(1)
    =\tfrac32\log_q n_j+O(1),
\]
where the constants can depend on the fixed data.
\end{theorem}

Only the arithmetic quotients themselves are covered by this
assertion. The proof says nothing about upper bounds after passing
to lower-degree factors. We allow fixed changes of the compact open
subgroups at finitely many places away from \(v,\mathfrak a\) and
infinity, in particular the modification in
Section~\ref{sec:example}. Such a change preserves the integrality
used in the lower bound. At each changed place every integral
power of a group element remains in a compact set, so its
eigenvalues and their inverses have absolute value at most one.

The lower bound is \eqref{eq:length}. We use strong approximation
away from \(v\) and infinity \cite[Theorem~2.3]{StrongApprox}.
Indeed \(G\) is simply connected and absolutely almost simple,
and \(G(F_v)\) is noncompact. In particular reduction at
\(\mathfrak a\) maps \(\Gamma_0\) onto
\(\mathrm{SL}_3(O/\mathfrak a^j)\), by prescribing an open residue
class there and the original levels at the other finite places
away from \(v\). For \(j\ge1\) with free vertex action, each
\(\Gamma_j\)-orbit splits into \([\Gamma_j:\Gamma_{j+1}]=Q^8\)
orbits at depth \(j+1\), by \eqref{eq:index}. Thus
\(\log_q n_j=8j\log_q Q+O(1)\).
It remains to find a nonidentity element of \(\Gamma_j\) moving
some vertex at most \(12j\log_q Q+O(1)\) edges.

\subsection{A trace criterion}

The trace will control translation length at \(v\).
The main issue is to realize a prescribed trace by an element
of the \emph{specified} integral lattice at all other places.
We must address two obstructions. At good inert places we need
a stable self-dual lattice. At split places a change of lattice may
require a matrix whose determinant has nonzero valuation.
We handle the first issue by choosing a Hermitian form on the cubic
extension generated by a root of the prescribed polynomial and the
second by choosing the determinant of an isometry.

For \(t\in E\) put
\[
 P_t(Z)=Z^3-tZ^2+\bar tZ-1 .
\]
At a split place of \(F\), the two coordinates of \(t\) freely
prescribe the two variable coefficients in the first cubic, and the
other cubic has the reciprocal roots.

Write \(C_r\) for the fixed compact open subgroup of \(G(F_r)\) at
\(r\ne v,\mathfrak a\). Outside a finite set \(S\) of such places
the following descriptions apply. At split places \(C_r\) is the
integral special linear group in one matrix component. At nonsplit
places the quadratic extension is unramified of odd residue
characteristic and \(C_r\) is the full stabilizer of a unimodular Hermitian lattice.
Indeed, away from finitely many places the cubic scalar algebra is
unramified or split and \(a,\bar a\) are units. Multiplication by
its integers and the unit-weight automorphism shift of
Section~\ref{sec:distance} give the full matrix order, as is seen
after unramified splitting, where the diagonal idempotents and
the shift generate all matrix units. In the nonsplit case stability of that
order under the involution makes all elementary divisors of its
Hermitian matrix equal. Indeed this matrix normalizes the full
matrix order, so it carries the reference lattice to a homothetic
one. Rescale by a power of the base uniformizer
to obtain a unimodular matrix \(H_r\).

Choose integral representatives of the ideal classes of \(E\)
coprime to the primes above \(S,v,\mathfrak a\).
Indeed, for any ideal \(I\), choose \(x\in I^{-1}\) outside
\(\mathfrak p I^{-1}\) at every forbidden prime \(\mathfrak p\)
by the Chinese remainder theorem. Then \(xI\) works.
Enlarge \(S\) by the split places under their supports. These extra
places will allow us to adjust the determinant without
disturbing any of the other split levels. We call finite places outside
\(S\cup\{v,\mathfrak a\}\) good. Use \(\pi_r\) for a uniformizer
of \(F_r\), and put \(\lambda=\pi_{\mathfrak a}^{j}\).

\begin{lemma}\label{lem:trace}
Suppose \(t\in E\) is integral outside \(w\), with
\(e=-\nu(t)>0\), and satisfies the following conditions.
\begin{enumerate}
 \item At every complex embedding,
 \(\Delta(t)=|t|^4-8\operatorname{Re}(t^3)+18|t|^2-27<0\).
 \item At each division factor the polynomial \(P_t\) is
 irreducible and its root field embeds in that factor.
 \item At every \(r\in S\), every element of \(G(F_r)\) of
 reduced characteristic polynomial \(P_t\) is \(G(F_r)\)-conjugate
 into \(C_r\).
 \item At \(\mathfrak a\), the polynomial
 \(\lambda^{-3}P_t(1+\lambda Z)\) is integral in both components.
\end{enumerate}
Then some element of \(\Gamma_j\) with trace \(t\) moves a vertex
by \(2e\) edges.
\end{lemma}

\begin{proof}
\emph{The field generated by a root.}
The number \(\Delta(t)\) is the discriminant of \(P_t\).
At each complex embedding the roots are stable under \(z\mapsto1/\bar z\). If two were off
the unit circle, they and the third would be
\(R e^{iu},R^{-1}e^{iu},e^{-2iu}\) for \(R>1\), giving a nonzero
real product of root differences, up to sign
\((R-R^{-1})(2\cos(3u)-R-R^{-1})\). Its square would be positive. Thus all
roots have modulus one.

Let \(W=E[\xi]\) with \(P_t(\xi)=0\), a field by irreducibility at
\(b\). The involution \(\iota\) extending the bar and sending
\(\xi\) to \(\xi^{-1}\) is complex conjugation in every embedding.
Its fixed field \(B\) is totally real cubic over \(F\) and \(W=BE\).
There is an \(E\)-embedding of \(W\) in \(D\) by
\cite[Proposition~2.7]{PrasadRapinchuk}. At matrix places use the
regular representation, and at division places use the root fields
in condition~(2). By \cite[Proposition~3.1]{PrasadRapinchuk} there is an
invertible \(\tau\)-symmetric \(b_0\) with
\(b_0^{-1}\tau(z)b_0=\iota(z)\) on \(W\).
Replacing \(b_0\) by \(b_0 c\) for \(c\in B^\times\) preserves these
properties. We choose \(c\) to control integral lattices as well
as the signs at infinity.

\smallskip
\noindent\emph{Self-duality at good inert places.}
At every good inert place \(r\notin S\) write \(E_r,W_r,B_r\) for
the corresponding scalar extensions to \(F_r\). The local space \(E_r^3\) is a free
rank-one \(W_r\)-module, since the three distinct eigencharacters
each occur once after splitting. Identify this space with \(W_r\). The form \(H_r b_0\) is
\[
 (z,z')\longmapsto
 \operatorname{Tr}_{W_r/E_r}(d_r\,\iota(z)z'),
 \qquad d_r\in B_r^\times .
\]
Indeed the adjoint identity moves \(z\) to the second argument
as \(\iota(z)\). The remaining linear functional has the stated
form by trace duality, and Hermitian symmetry forces
\(\iota(d_r)=d_r\).
At almost all \(r\) we can identify the reference lattice with
\(\mathcal O_{W_r}\), since \(\mathcal O_W\) acts integrally away
from finitely many places and every full local fractional ideal
is principal. Then \(d_r\) is a unit almost everywhere by
unimodularity of \(H_r b_0\) and of the trace pairing there.

For \(s\mid r\) in \(B\) let \(D_s\) be the different exponent of
\(B_s/F_r\). Unramified base change to \(E_r\) preserves the integer
rings and extends the trace-dual lattice. Thus the different of
\(W_r/E_r\) has exponent \(D_s\) above \(s\). Whenever \(s\) is
inert in \(W\), require
\[
 v_s(c)\equiv-D_s-v_s(d_r)\pmod2 .
\]
To see the role of this condition, the dual of a fractional
ideal \(I_r\) for \(H_r b_0c\) is
\[
 I_r^\#=(c d_r)^{-1}\mathfrak D_{W_r/E_r}^{-1}\iota(I_r)^{-1},
\]
where \(\mathfrak D\) denotes the different.
To achieve \(I_r^\#=I_r\), choose ideal exponent \((-D_s-v_s(c d_r))/2\) over an inert \(s\),
and two exponents summing to \(-D_s-v_s(c d_r)\) over a split \(s\).
The lattice is stable under \(\xi,\xi^{-1}\) by integrality.

At infinity the three primitive idempotents of the split algebra
of \(W\) are self-adjoint for \(b_0\), so their lines are mutually
orthogonal. Choose \(c_0\in B^\times\) by weak approximation with
signs making \(b_0c_0\) positive definite everywhere at infinity.
Form the product \(\mathfrak c\) of the finitely many primes where
the required parity of \(c_0\) fails. The quadratic extension
\(W/B\) ramifies at a finite place over \(v\), since some completion
of the cubic \(B/F\) there has odd degree and \(E/F\) has
ramification index two. Thus \(W\) is disjoint over \(B\) from the
narrow Hilbert class field of \(B\). By the ray class theorem
\cite[Ch.~V, Theorems~3.5--3.6 and~3.23]{MilneCFT} for all real places
and Chebotarev in the compositum, there is a prime in the inverse
narrow class of \(\mathfrak c\) splitting in \(W\).
Multiply \(\mathfrak c\) by this prime and take a totally positive
generator \(c_1\) of the product. Then \(c=c_0c_1\) works.

Put \(b_1=b_0c\) and \(d=\Nrd(b_1)\in F^\times\).
For any \(z\in E^\times\) with \(z\bar z=1\) we can solve
\begin{equation}\label{eq:tower-torsor}
 \tau(h)h=d b_1,\qquad \Nrd(h)=d^2 z,\qquad h\in D^\times .
\end{equation}
Indeed the equations are compatible since \(\Nrd(d b_1)=d^4\).
The solution set is a torsor under left multiplication by \(G\),
since the ratio \(h' h^{-1}\) of two solutions is special unitary.
At every real completion, take the positive Hermitian square
root of \(d b_1\) and multiply on the left by a unitary matrix
whose determinant corrects its phase. Thus the torsor has a
real point at every place above infinity.
Since \(G\) is simply connected and semisimple, the Hasse principle
gives injectivity of
\(H^1(F,G)\to\prod_{r\mid\infty}H^1(F_r,G)\)
\cite[proof of Lemma~4.3]{PrasadRapinchuk}.
The torsor therefore has a rational point. Then \(g=h\xi h^{-1}\) has
polynomial \(P_t\) and belongs to \(G(F)\). Indeed
\[
 \tau(g)g=\tau(h)^{-1}\tau(\xi)d b_1\xi h^{-1}
 =\tau(h)^{-1}d b_1\iota(\xi)\xi h^{-1}=1
\]
and \(\Nrd(g)=N_{W/E}(\xi)=1\).

\smallskip
\noindent\emph{Putting the element in the chosen level.}
At every place in \(S\) condition~(3) guarantees a local
\(G\)-conjugate in the prescribed level.
For the good inert places the following works for any choice
of \(z\) in \eqref{eq:tower-torsor}. At such a place the
valuation of \(d\) is even, by comparing the Gram determinants of
\(H_r b_1\) in the reference basis and the self-dual basis of \(I_r\).
The change factor is a norm from the unramified quadratic extension.
Hence \(\pi_r^{-v_r(d)/2}I_r\) is self-dual for \(d H_r b_1\), and
its image by \(h\) is a \(g\)-stable self-dual lattice for \(H_r\).
It is isometric to the reference lattice by splitting off norm-one
vectors successively using the residue form and surjectivity of the
norm on units. Correct the determinant of the isometry by acting on
one orthonormal basis vector in the reference lattice.

For each split \(r\notin S\), including \(\mathfrak a\), select a
component \(\rho\) of \(E\). Before choosing \(z\) and solving for \(h\), take a
\(\xi\)-stable lattice \(\Lambda_r\) there using the companion
basis. At almost all places use the reference lattice since \(\xi\)
is rational in \(D\). At \(\mathfrak a\) use the power basis for
\((\xi-1)/\lambda\). Since
\[
 \lambda^{-3}P_t(1+\lambda Z)
 =Z^3+\frac{3-t}{\lambda}Z^2
  +\frac{3-2t+\bar t}{\lambda^2}Z
  +\frac{\bar t-t}{\lambda^3}
\]
is integral by condition~(4), the resulting lattice is stable under
\((\xi-1)/\lambda\), as required for identity congruence.

Write \(t_r\) for the valuation of the determinant of a basis of
\(\Lambda_r\) in reference coordinates. Choose the parameter \(z\)
in \eqref{eq:tower-torsor} so that
\[
 v_\rho(z)=-t_r-2v_r(d)
\]
at every selected component. To do this form the fractional
\(E\)-ideal with these finitely supported exponents and zero elsewhere.
Multiply by our representative of its inverse class and write
\((\alpha_0)\) for the product. The added split support lies over \(S\), and nonsplit
prime ideals are fixed by the bar. Hence \(z=\alpha_0/\bar\alpha_0\)
has the required valuations.
Fix this \(z\) and solve \eqref{eq:tower-torsor}.
Now \(h\Lambda_r\) has determinant valuation zero since
\(v_\rho(\Nrd(h))=2v_r(d)+v_\rho(z)\). We can
scale a basis vector by a unit to make the determinant one.
Conjugating by the inverse basis matrix gives the required
integral action, congruent to the identity at \(\mathfrak a\)
to depth \(j\). The other component is determined by unitarity.

The local conjugators may be taken to be the identity almost
everywhere. The set of conjugators putting \(g\) into the given
away level is thus nonempty and open in the adeles outside \(v\)
and infinity. Strong approximation gives a single conjugator in
\(G(F)\). We have realized \(P_t\) in \(\Gamma_j\).

\smallskip
\noindent\emph{Displacement.}
The Newton polygon of \(P_t\) has vertices
\((0,0),(1,-e),(2,-e),(3,0)\). Its roots have distinct valuations
\(e,0,-e\) and lie in \(E_w\) since each valuation occurs once
and is Galois invariant. The unitary relation pairs the two
outer eigenlines nontrivially with each other and makes them
isotropic. The middle line is their orthogonal complement.
Normalize the outer pairing to one. With the ambient Gram matrix
equal to \(J\), comparison of Gram determinants shows that the
middle norm is the quadratic norm of the basis determinant.
Dividing the middle vector by this determinant gives a
special-unitary change of basis. We get conjugacy to \(a(u)\)
with \(|\nu(u)|=e\), so some apartment vertex is moved by \(2e\).
\end{proof}

\subsection{Choosing the trace}

\begin{proof}[Proof of Theorem~\ref{thm:tower-sharp}]
We first specify fixed nonempty open conditions on integral traces
at the places of \(S\) to enforce conditions~(2) and~(3) of
Lemma~\ref{lem:trace}.

\smallskip
\noindent\emph{Matrix places.}
At a split matrix place take a diagonal element with entries
\(u,1,u^{-1}\) for \(u\in F_r^\times\) close enough to one to
belong to \(C_r\), with \(u\ne\pm1\). Require the first cubic to
be sufficiently close to its characteristic polynomial. There are
three distinct roots in \(F_r\) near the given roots by Hensel's
lemma. Every local group element of this polynomial is conjugate
into \(C_r\) by diagonalizing and scaling one basis vector to
correct the determinant.

At a nonsplit place use the same diagonal element in the
antidiagonal basis of Section~\ref{sec:distance}. Again require
closeness of the cubic. The roots in the quadratic field near
\(u,u^{-1}\) are exchanged by \(z\mapsto\bar z^{-1}\) and the
middle root is fixed, by continuity and separation of the roots.
The outer eigenlines of a local unitary element are thus isotropic
and pair nontrivially, with the middle line their orthogonal
complement. Normalize the basis as in Lemma~\ref{lem:trace} to get a
special-unitary change of basis. The diagonalized
element belongs to \(C_r\) by closeness.

\smallskip
\noindent\emph{Division places.}
These lie over split places, including \(b\). In the first local
division factor take a noncentral element \(y\), which generates a
cubic field \(L'\) since its degree divides nine and is less than
nine. For \(s=1+\pi_r^N y\) with \(N\) large,
\(s^3/N_{L'/F_r}(s)\) has norm one, is arbitrarily close to one
and still generates \(L'\), since
\((s^3-1)/\pi_r^N\to3y\notin F_r\).
Require the first cubic to be sufficiently close to its polynomial.
It has a root in \(L'\) outside \(F_r\) by simple-root lifting and
hence is irreducible with root field \(L'\). The reciprocal statement
holds in the opposite factor. We can also ensure that every local
element \(g\) of this polynomial belongs to \(C_r\).
Indeed \(\Nrd(g-1)=-P_t(1)\) can be made arbitrarily small, and the
absolute reduced norm has positive minimum on a compact unit sphere
in the division algebra. Homogeneity then forces \(g-1\) to
be small in the algebra itself.

\smallskip
\noindent\emph{Simultaneous approximation.}
Shrink the conditions just imposed to residue classes modulo a fixed
ideal \(\mathfrak d\) of \(E\) supported over \(S\). Put
\[
 L_j=\lceil3j\log_q Q\rceil+C,\qquad
 \mathfrak b_j=(\mathfrak a^{3j}v^{-L_j})\mathcal O_E ,
\]
using \(v\) also for its prime ideal. In \(3+\mathfrak b_j\) the
prescribed residues select a coset of \(\mathfrak d\mathfrak b_j\)
by the Chinese remainder theorem. For a fractional ideal \(I\)
of \(E\), Minkowski's convex body theorem gives a nonzero \(z\in I\)
with maximum archimedean absolute value
\(O_E(N(I)^{1/[E:\mathbb Q]})\). Multiplying a fixed fundamental domain of \(\mathcal O_E\)
by \(z\) gives this same bound on the covering radius of the
sublattice \(z\mathcal O_E\), hence also of \(I\). Since
\[
 N(\mathfrak d\mathfrak b_j)
  =N(\mathfrak d)Q^{6j}q^{-2L_j}
  \le N(\mathfrak d) q^{-2C},
\]
a large fixed positive integer \(C\) allows us to choose \(t\) in this coset with
\(|t|<1\) at every complex embedding. Irreducibility at \(b\)
forces \(t\ne0\). Thus \(t\) cannot be an algebraic integer, since
its absolute field norm is less than one. The only possible
denominator is at \(w\). Since \(v\mathcal O_E=w^2\), we get
\[
 -2L_j\le \nu(t)<0 .
\]
At each complex embedding \(|t|<1\) gives
\(\Delta(t)<1+8+18-27=0\). Finally \(t,\bar t\equiv3\bmod
\lambda^3\) at \(\mathfrak a\), which gives condition~(4).
Lemma~\ref{lem:trace} supplies a displacement of at most
\(4L_j=12j\log_q Q+O(1)\). The geodesic projects to a
nonbacktracking closed walk on every sufficiently deep level,
hence contains a cycle.
\end{proof}

\section{Exact girth in the cubic example}\label{sec:closed}

Here we return to the explicit matrices of Section~\ref{sec:example},
including the full lattice stabilizer at \(109\). The roles of \(17\) and \(2\) lead to a rounding problem. At \(17\) the
imaginary part of a trace has to be divisible by \(17^{3j}\).
At \(2\) its denominator determines a possible translation length.

\begin{theorem}\label{thm:closed}
For the graphs of Theorem~\ref{thm:example}, \(g_1=46\) and
\[
 g_j=4\left\lceil 3j\log_2 17-\log_2(3\sqrt3/2)\right\rceil-2
 \qquad (j\ge2).
\]
\end{theorem}

\subsection{The trace restrictions}

We have already determined \(g_1\). Write \(m=17^j\).
If a nonidentity congruence element \(g\) moves a vertex by
\(r\) edges, its trace \(T\) satisfies
\(2^{\lceil r/4\rceil}T\in\mathbb Z[i]\) by the trace estimate in
Section~\ref{sec:distance}. The imaginary part of this Gaussian
integer is a nonzero multiple of \(m^3\) by the two congruences
on \(T-\bar T=\Nrd(g-1)\). At infinity the three eigenvalues
are \(e^{i\theta_u}\), \(0<\theta_u<2\pi\), as none equals one.
Their arguments sum to \(2\pi\) or \(4\pi\).
Concavity of \(\log\sin\) on \((0,\pi)\) gives
\[
 2|\operatorname{Im} T|=|\Nrd(g-1)|
   =8\prod_{u=1}^3\sin(\theta_u/2)\le 3\sqrt3 .
\]
Thus \(\lceil r/4\rceil\ge\lceil\log_2(2m^3/(3\sqrt3))\rceil\).
Since \(r\) is even, this proves the lower bound.

For the reverse bound we apply Lemma~\ref{lem:trace} with
\(S=\{5\}\). We verify the hypotheses for this choice.
The ring \(\mathbb Z[i]\) is principal, so no extra split places
are needed for ideal classes. The chosen compact at the split
matrix place \(109\) is the full stabilizer of a lattice in the
first factor by definition. Away from \(2,5,109\), the
cubic extension \(M/E\) is unramified or split and both
\(a,\bar a\) are units, so the full matrix order argument of
Section~\ref{sec:tower-sharp} applies. At \(5\) use the component
where \(a\) has valuation one. The local order is exactly the
nonnegative valuation ring by the minimum formula in
Section~\ref{sec:arithmetic}, since \(\bar a\) is a unit.
Every nonzero element is a power of \(u\) times a unit of this order,
with \(\Nrd(u)=\gamma\) of valuation one.
Every norm-one element therefore lies in the initial level.
The opposite component is forced by unitarity. Hence the
conjugacy requirement at \(5\) is automatic.
An irreducible reduction of \(P_T\) at either prime over \(5\)
provides an unramified cubic field, already present in the
division algebra. At the other prime the roots are the reciprocals,
so this also verifies the embedding condition there.

\subsection{Rounding at the cusp}

For \(j\ge2\) set
\[
 m=17^j,\qquad
 \alpha=3\log_2 17,\quad \beta=\log_2(3\sqrt3/2),\quad
 k=\lceil\alpha j-\beta\rceil,\quad
 \epsilon=k-\alpha j+\beta .
\]
We have \(0<\epsilon<1\) by unique factorization. To realize the lower bound, we must fit a trace with imaginary
part \(m^3/2^k\) inside the region of negative discriminant.
This region narrows to a cusp as \(\epsilon\) approaches zero.
The following estimate gives room for the required congruences.

\begin{lemma}\label{lem:spacing}
For every \(j\ge2\), \(\epsilon^3m^2>7000\).
\end{lemma}
\begin{proof}
For \(2\le j\le5\), \(k=12j\), and lower bounds for
\(\epsilon\) in order are \(0.8,0.5,0.3,0.06\). These suffice.
For the next two ranges we use the following rational enclosures.
Define
\[
\begin{aligned}
 P_*&=14983056683645165033839543254,\\
 Q_*&=1221870980080633158673481635,\\
 R_*&=1683058546140182355793675962 .
\end{aligned}
\]
Then
\[
\begin{aligned}
 -0.004&<141\alpha-1729<-0.003,&
 0.21&<141\beta-194<0.23,\\
 0&<Q_*\alpha-P_*<10^{-27},&
 1/5&<Q_*\beta-R_*<1/4.
\end{aligned}
\]
All these comparisons follow by substituting
\(z=1/3,1/5,1/33\) into
\[
 0<\log\frac{1+z}{1-z}
  -2\sum_{i=0}^{94}\frac{z^{2i+1}}{2i+1}
 \le\frac{2z^{191}}{191(1-z^2)}
\]
and using
\(\alpha=12+3\log(17/16)/\log2\),
\(\beta=1/2+3\log(3/2)/(2\log2)\).
For \(6\le j<100\), \(141\epsilon\) differs from an integer by
\((141\beta-194)-j(141\alpha-1729)\in(0.21,0.63)\).
Thus \(\epsilon>10^{-3}\), which suffices already at \(j=6\).
For \(100\le j\le10^{25}\), \(Q_*\epsilon\) differs from an integer by
\((Q_*\beta-R_*)-j(Q_*\alpha-P_*)\in(0.19,0.25)\), giving
\(\epsilon>10^{-29}\). Again this suffices at the lower endpoint.

For \(j>10^{25}\) use the Baker--W\"ustholz lower bound
\cite{BW}, in the integer form of \cite[Theorem~3.1]{ESY}, on the positive linear form
\[
 2\epsilon\log 2=(2k-2)\log2+3\log3-6j\log17 .
\]
The maximum coefficient in absolute value is below \(32j\).
For these three rational integers the constant multiplying
\(\log(32j)\) in the negative exponent is less than
\(18\cdot24\cdot3^4\cdot32^5\cdot2\cdot1\cdot2\cdot3<10^{20}\),
using modified heights at most \(1,2,3\). Hence
\(\epsilon>\tfrac12(32j)^{-10^{20}}\).
Now
\(\log(56000)+3\cdot10^{20}\log(32j)<2j\log17\)
at \(j=10^{25}\) and the right side has the larger derivative
thereafter. This proves the lemma.
\end{proof}

\begin{proof}[Completion of the proof of Theorem~\ref{thm:closed}]
Set \(y=m^3/2^k\), \(s=2y/\sqrt3=3\cdot2^{-\epsilon}\) and
\(x_0=-s/2\). Choose an odd integer \(b'\) so that
\(x=3+m^2 b'/2^k\) is congruent to \(1\) modulo \(5\) and
\[
 x_0\le x<x_0+10y/m .
\]
Since \(m^2/2^k\) is a unit modulo \(5\), the congruence
and oddness specify one residue class of \(b'\) modulo ten.
The step in \(x\) is \(10m^2/2^k=10y/m\).
Then \(0\le x-x_0<26/m\) and \(x<0\).
For \(T=x+iy\), the polynomial
\(P_T(Z)=Z^3-TZ^2+\bar T Z-1\)
has no root modulo \(5\) at \(i\equiv2\). Indeed it reduces to
\((Z-1)(Z^2+1)-2y Z(Z+1)\) with \(y\ne0\bmod5\),
and substitution of the five residues gives the assertion.

Write \(\Delta(x,y)=(x^2+y^2)^2-8(x^3-3xy^2)+18(x^2+y^2)-27\).
We have
\[
 \Delta(x_0,y)=(s+1)(s-3)^3\le-8\epsilon^3,\qquad
 \partial_x\Delta(x_0,y)=-2s(s-3)^2\le0,
\]
since \(3/2<s<3\) and \(1-2^{-\epsilon}\ge\epsilon/2\) by concavity
on \([0,1]\).
Throughout the segment,
\(\partial_x^2\Delta=12x^2+4y^2-48x+36\le162\).
Taylor's formula and Lemma~\ref{lem:spacing} give
\[
 \Delta(x,y)\le-8\epsilon^3+81(26/m)^2<0 .
\]
Both coordinates of \(2^k T\) are odd, so its Gaussian
norm is \(2\bmod 4\) and \(\nu(T)=1-2k\). At \(17\) both \(T-3,\bar T-3\) are divisible by
\(m^2\) and \(T-\bar T\) by \(m^3\). These are exactly the
divisibilities needed for the integral polynomial
\(m^{-3}P_T(1+mZ)\).

We now have all four hypotheses of Lemma~\ref{lem:trace}.
The trace \(T\) is integral away from \(2\). The lemma gives an element of \(\Gamma(j)\) moving some
vertex by \(2(2k-1)\) edges. The projected geodesic contains a cycle
of length at most \(4k-2\), which equals the lower bound.
\end{proof}

\paragraph{Acknowledgment.}
The proofs in this paper were developed and checked with assistance from AI tools provided by OpenAI.


\begin{thebibliography}{99}
\raggedright
\setlength{\itemsep}{5pt}
\interlinepenalty=10000
\bibitem{PartSize}
E. Badalov, Simple bipartite Ramanujan graphs at every sufficiently large part size, preprint, 2026.
\href{https://doi.org/10.6084/m9.figshare.35184244.v1}{doi:10.6084/m9.figshare.35184244.v1}.
\bibitem{Badulescu}
A. I. Badulescu, Global Jacquet--Langlands correspondence, multiplicity one and classification of automorphic representations, with an appendix by N. Grbac, \emph{Invent. Math.} \textbf{172} (2008), 383--438.
\href{https://arxiv.org/abs/0704.2920v1}{arXiv:0704.2920v1}.
\href{https://doi.org/10.1007/s00222-007-0104-8}{doi:10.1007/s00222-007-0104-8}.
\bibitem{BHP}
R. C. Baker, G. Harman, and J. Pintz, The difference between consecutive primes, II, \emph{Proc. London Math. Soc.} \textbf{83} (2001), 532--562.
\href{https://doi.org/10.1112/plms/83.3.532}{doi:10.1112/plms/83.3.532}.
\bibitem{BW}
A. Baker and G. W\"ustholz, Logarithmic forms and group varieties, \emph{J. Reine Angew. Math.} \textbf{442} (1993), 19--62.
\href{https://doi.org/10.1515/crll.1993.442.19}{doi:10.1515/crll.1993.442.19}.
\bibitem{BC}
C. Ballantine and D. Ciubotaru, Ramanujan bigraphs associated with \(\mathrm{SU}(3)\) over a \(p\)-adic field, \emph{Proc. Amer. Math. Soc.} \textbf{139} (2011), 1939--1953.
\href{https://arxiv.org/abs/1005.3504v1}{arXiv:1005.3504v1}.
\href{https://doi.org/10.1090/S0002-9939-2011-10856-6}{doi:10.1090/S0002-9939-2011-10856-6}.
\bibitem{BFG}
C. Ballantine, B. Feigon, R. Ganapathy, J. Kool, K. Maurischat, and A. Wooding, Explicit construction of Ramanujan bigraphs, in \emph{Women in Numbers Europe}, Assoc. Women Math. Ser. 2, Springer, 2015, 1--16.
\href{https://arxiv.org/abs/1502.02739v1}{arXiv:1502.02739v1}.
\href{https://doi.org/10.1007/978-3-319-17987-2_1}{doi:10.1007/978-3-319-17987-2\_1}.
\bibitem{BernstineLinial}
A. Bernstine and N. Linial, An approach to the girth problem in cubic graphs, \emph{J. Graph Theory} \textbf{111} (2026), 17--26.
\href{https://arxiv.org/abs/2206.14638v1}{arXiv:2206.14638v1}.
\href{https://doi.org/10.1002/jgt.23289}{doi:10.1002/jgt.23289}.
\bibitem{BiggsHoare}
N. L. Biggs and M. J. Hoare, The sextet construction for cubic graphs, \emph{Combinatorica} \textbf{3} (1983), 153--165.
\href{https://doi.org/10.1007/BF02579289}{doi:10.1007/BF02579289}.
\bibitem{BorelAdeles}
A. Borel, Some finiteness properties of adele groups over number fields, \emph{Publ. Math. IH\'{E}S} \textbf{16} (1963), 5--30.
\href{https://doi.org/10.1007/BF02684289}{doi:10.1007/BF02684289}.
\bibitem{BT}
F. Bruhat and J. Tits, Groupes r\'eductifs sur un corps local, I. Donn\'ees radicielles valu\'ees, \emph{Publ. Math. IH\'{E}S} \textbf{41} (1972), 5--251.
\href{https://doi.org/10.1007/BF02715544}{doi:10.1007/BF02715544}.
\bibitem{Casselman}
W. Casselman, Introduction to the theory of admissible representations of \(p\)-adic reductive groups, notes, May 1995.
\href{https://personal.math.ubc.ca/~cass/research/pdf/p-adic-book.pdf}{Author version}.
\bibitem{ChanFlicker}
P.-S. Chan and Y. Z. Flicker, Cyclic odd degree base change lifting for unitary groups in three variables, \emph{Int. J. Number Theory} \textbf{5} (2009), 1247--1309.
\href{https://people.math.osu.edu/flicker.1/cf.pdf}{Author copy}.
\href{https://doi.org/10.1142/S1793042109002687}{doi:10.1142/S1793042109002687}.
\bibitem{Chiu}
P. Chiu, Cubic Ramanujan graphs, \emph{Combinatorica} \textbf{12} (1992), 275--285.
\href{https://doi.org/10.1007/BF01285816}{doi:10.1007/BF01285816}.
\bibitem{Ljubljana}
M. Conder, A. Malni\v{c}, D. Maru\v{s}i\v{c}, T. Pisanski, and P. Poto\v{c}nik, The edge-transitive but not vertex-transitive cubic graph on 112 vertices, \emph{J. Graph Theory} \textbf{50} (2005), 25--42.
\href{https://doi.org/10.1002/jgt.20089}{doi:10.1002/jgt.20089}.
\bibitem{ConderPotocnik}
M. Conder and P. Poto\v{c}nik, Edge-transitive cubic graphs: analysis, cataloguing and enumeration, \emph{J. Algebra} \textbf{685} (2026), 703--737.
\href{https://doi.org/10.1016/j.jalgebra.2025.07.035}{doi:10.1016/j.jalgebra.2025.07.035}.
\href{https://arxiv.org/abs/2502.02250v1}{arXiv:2502.02250v1}.
\bibitem{Dahan}
X. Dahan, Regular graphs of large girth and arbitrary degree, \emph{Combinatorica} \textbf{34} (2014), 407--426.
\href{https://arxiv.org/abs/1110.5259v4}{arXiv:1110.5259v4}.
\href{https://doi.org/10.1007/s00493-014-2897-6}{doi:10.1007/s00493-014-2897-6}.
\bibitem{DMZ}
R. Dalal, A. M\'inguez, and J. Zou, Ramanujan complexes from unitary groups over number fields, preprint, 2026.
\href{https://arxiv.org/abs/2603.06156v1}{arXiv:2603.06156v1}.
\bibitem{DKW}
M. Dinitz, R. Krauthgamer, and T. Wagner, Towards resistance sparsifiers, \emph{APPROX/RANDOM 2015}, LIPIcs \textbf{40}, 738--755.
\href{https://arxiv.org/abs/1506.07568v1}{arXiv:1506.07568v1}.
\href{https://doi.org/10.4230/LIPIcs.APPROX-RANDOM.2015.738}{doi:10.4230/LIPIcs.APPROX-RANDOM.2015.738}.
\bibitem{Double}
Double Agent, \(d\)-regular graphs of girth \((8/5)\log_{d-1}n\).
Preprint, October 2026.
\href{https://www.doubleai.com/papers/girth85.pdf}{\texttt{doubleai.com/papers/girth85.pdf}}.
Lean archive, accessed December 29, 2026.
\url{https://www.doubleai.com/papers/girth85-lean.zip}.
In \texttt{girth85-lean/} see
\texttt{Girth85Design/Assembly85.lean}, lines~8--15,
\texttt{Girth85Design/Family85.lean}, lines~10--12,
\texttt{Girth/Graph/Quotient.lean}, lines~335--342,
and \texttt{FinalCheck.lean}, lines~4--8.
\bibitem{EL}
D. Ellis and N. Linial, On regular hypergraphs of high girth, \emph{Electron. J. Combin.} \textbf{21} (2014), P1.54.
\href{https://arxiv.org/abs/1302.5090v5}{arXiv:1302.5090v5}.
\href{https://doi.org/10.37236/3851}{doi:10.37236/3851}.
\bibitem{ESY}
K. Etessami, A. Stewart, and M. Yannakakis, A note on the complexity of comparing succinctly represented integers, with an application to maximum probability parsing, \emph{ACM Trans. Comput. Theory} \textbf{6} (2014), article 9.
\href{https://arxiv.org/abs/1304.5429v3}{arXiv:1304.5429v3}.
\href{https://doi.org/10.1145/2601327}{doi:10.1145/2601327}.
\bibitem{EFMP}
S. Evra, B. Feigon, K. Maurischat, and O. Parzanchevski, Ramanujan bigraphs, preprint, 2026.
\href{https://arxiv.org/abs/2312.06507v3}{arXiv:2312.06507v3}.
\bibitem{FriezeMolloy}
A. M. Frieze and M. Molloy, Splitting an expander graph, \emph{J. Algorithms} \textbf{33} (1999), 166--172.
\href{https://doi.org/10.1006/jagm.1999.1023}{doi:10.1006/jagm.1999.1023}.
\bibitem{Goldschmidt}
D. M. Goldschmidt, Automorphisms of trivalent graphs, \emph{Ann. of Math.} (2) \textbf{111} (1980), 377--406.
\href{https://doi.org/10.2307/1971203}{doi:10.2307/1971203}.
\bibitem{HPS}
C. Hall, D. Puder, and W. F. Sawin, Ramanujan coverings of graphs, \emph{Adv. Math.} \textbf{323} (2018), 367--410.
\href{https://arxiv.org/abs/1506.02335v4}{arXiv:1506.02335v4}.
\href{https://doi.org/10.1016/j.aim.2017.10.042}{doi:10.1016/j.aim.2017.10.042}.
\bibitem{HM}
P. de la Harpe and A. Musitelli, Expanding graphs, Ramanujan graphs, and 1-factor perturbations, \emph{Bull. Belg. Math. Soc. Simon Stevin} \textbf{13} (2006), 673--680.
\href{https://arxiv.org/abs/math/0503330v1}{arXiv:math/0503330v1}.
\bibitem{JRT}
A. Jambulapati, V. Reis, and K. Tian, Linear-sized sparsifiers via near-linear time discrepancy theory, \emph{SODA 2024}, 5169--5208.
\href{https://arxiv.org/abs/2305.08434v1}{arXiv:2305.08434v1}.
\href{https://doi.org/10.1137/1.9781611977912.186}{doi:10.1137/1.9781611977912.186}.
\bibitem{KMSW}
T. Kaletha, A. M\'inguez, S. W. Shin, and P.-J. White, Endoscopic classification of representations: Inner forms of unitary groups, preprint, 2014.
\href{https://arxiv.org/abs/1409.3731v3}{arXiv:1409.3731v3}.
\bibitem{KLS}
R. Kyng, K. Luh, and Z. Song, Four deviations suffice for rank 1 matrices, \emph{Adv. Math.} \textbf{375} (2020), 107366.
\href{https://arxiv.org/abs/1901.06731v4}{arXiv:1901.06731v4}.
\href{https://doi.org/10.1016/j.aim.2020.107366}{doi:10.1016/j.aim.2020.107366}.
\bibitem{LZ}
L. C. Lau and H. Zhou, A spectral approach to network design, \emph{STOC 2020}, 826--839.
Numbering follows \href{https://arxiv.org/abs/2003.07810v2}{arXiv:2003.07810v2}.
\href{https://doi.org/10.1145/3357713.3384313}{doi:10.1145/3357713.3384313}.
\bibitem{LUW}
F. Lazebnik, V. A. Ustimenko, and A. J. Woldar, A new series of dense graphs of high girth, \emph{Bull. Amer. Math. Soc.} \textbf{32} (1995), 73--79.
\href{https://arxiv.org/abs/math/9501231v1}{arXiv:math/9501231v1}.
\href{https://doi.org/10.1090/S0273-0979-1995-00569-0}{doi:10.1090/S0273-0979-1995-00569-0}.
\bibitem{LuWang}
Z. P. Lu and H. Z. Wang, Normal edge-transitive bi-Cayley graphs of prime valency over nonabelian simple groups, preprint, 2026.
\href{https://arxiv.org/abs/2611.31759v1}{arXiv:2611.31759v1}.
\bibitem{LPS}
A. Lubotzky, R. Phillips, and P. Sarnak, Ramanujan graphs, \emph{Combinatorica} \textbf{8} (1988), 261--277.
\href{https://doi.org/10.1007/BF02126799}{doi:10.1007/BF02126799}.
\bibitem{Ludwig}
J. Ludwig, \(p\)-adic functoriality for inner forms of unitary groups in three variables, \emph{Math. Res. Lett.} \textbf{21} (2014), 141--148.
\href{https://arxiv.org/abs/1208.1252v2}{arXiv:1208.1252v2}.
\href{https://doi.org/10.4310/MRL.2014.v21.n1.a12}{doi:10.4310/MRL.2014.v21.n1.a12}.
\bibitem{MSSI}
A. W. Marcus, D. A. Spielman, and N. Srivastava, Interlacing families I: Bipartite Ramanujan graphs of all degrees, \emph{Ann. of Math.} \textbf{182} (2015), 307--325.
\href{https://arxiv.org/abs/1304.4132v2}{arXiv:1304.4132v2}.
\href{https://doi.org/10.4007/annals.2015.182.1.7}{doi:10.4007/annals.2015.182.1.7}.
\bibitem{Margulis}
G. A. Margulis, Explicit group-theoretical constructions of combinatorial schemes and their application to the design of expanders and concentrators, \emph{Problems Inform. Transmission} \textbf{24} (1988), 39--46.
\href{https://www.mathnet.ru/eng/ppi686}{Math-Net.Ru, ppi686}.
\bibitem{Marshall}
S. Marshall, Endoscopy and cohomology growth on \(U(3)\), \emph{Compos. Math.} \textbf{150} (2014), 903--910.
\href{https://doi.org/10.1112/S0010437X13007720}{doi:10.1112/S0010437X13007720}.
\bibitem{Maurischat}
K. Maurischat, On unitary groups associated to division algebras of degree three, preprint, 2017.
\href{https://arxiv.org/abs/1712.06821v1}{arXiv:1712.06821v1}.
\bibitem{MM}
T. McKenzie and S. Mohanty, High-girth near-Ramanujan graphs with lossy vertex expansion, \emph{ICALP 2021}, LIPIcs \textbf{198}, article 96.
\href{https://doi.org/10.4230/LIPIcs.ICALP.2021.96}{doi:10.4230/LIPIcs.ICALP.2021.96}.
\bibitem{MilneCFT}
J. S. Milne, \emph{Class Field Theory}, version 4.03, 2020.
\href{https://www.jmilne.org/math/CourseNotes/CFTc.pdf}{Course notes}.
\bibitem{Morgenstern}
M. Morgenstern, Existence and explicit constructions of \(q+1\) regular Ramanujan graphs for every prime power \(q\), \emph{J. Combin. Theory Ser. B} \textbf{62} (1994), 44--62.
\href{https://doi.org/10.1006/jctb.1994.1054}{doi:10.1006/jctb.1994.1054}.
\bibitem{Nagura}
J. Nagura, On the interval containing at least one prime number, \emph{Proc. Japan Acad.} \textbf{28} (1952), 177--181.
\href{https://doi.org/10.3792/pja/1195570997}{doi:10.3792/pja/1195570997}.
\bibitem{PanZhang}
J. Pan and Y. Zhang, On cubic semisymmetric bi-Cayley graphs on nonabelian simple groups, \emph{AIMS Math.} \textbf{7} (2022), 12689--12701.
\href{https://doi.org/10.3934/math.2022702}{doi:10.3934/math.2022702}.
\bibitem{Paredes}
P. Paredes, Spectrum preserving short cycle removal on regular graphs, \emph{STACS 2021}, LIPIcs \textbf{187}, article 55.
\href{https://doi.org/10.4230/LIPIcs.STACS.2021.55}{doi:10.4230/LIPIcs.STACS.2021.55}.
\bibitem{PrasadRapinchuk}
G. Prasad and A. S. Rapinchuk, Local--global principles for embedding of fields with involution into simple algebras with involution, \emph{Comment. Math. Helv.} \textbf{85} (2010), 583--645.
\href{https://arxiv.org/abs/0806.0596v5}{arXiv:0806.0596v5}.
\href{https://doi.org/10.4171/CMH/206}{doi:10.4171/CMH/206}.
\bibitem{Ramos}
A. Ramos, Cayley graphs from quaternion orders of class number one: the exact girth of the congruence families, and upper bounds for cages of degree 5 and 6, preprint, 2026.
\href{https://doi.org/10.5281/zenodo.25554380}{doi:10.5281/zenodo.25554380}.
\bibitem{StrongApprox}
A. S. Rapinchuk, Strong approximation for algebraic groups, in \emph{Thin Groups and Superstrong Approximation}, Cambridge University Press, 2014, 269--298.
\href{https://doi.org/10.1017/9781009701228.014}{doi:10.1017/9781009701228.014}. Numbering follows
\href{https://arxiv.org/abs/1207.4425v1}{arXiv:1207.4425v1}.
\bibitem{Satake}
S. Satake, On high-girth expander graphs with localized eigenvectors, \emph{J. Ramanujan Math. Soc.} \textbf{36} (2021), 275--281.
\href{https://arxiv.org/abs/2101.08648v1}{arXiv:2101.08648v1}.
\bibitem{Stulemeijer}
T. Stulemeijer, Chabauty limits of algebraic groups acting on trees: the quasi-split case, \emph{J. Inst. Math. Jussieu} \textbf{19} (2020), 1031--1091.
\href{https://doi.org/10.1017/S1474748018000282}{doi:10.1017/S1474748018000282}. Numbering follows
\href{https://arxiv.org/abs/1610.08454v3}{arXiv:1610.08454v3}.
\bibitem{Tillich}
J.-P. Tillich and G. Z\'emor, Optimal cycle codes constructed from Ramanujan graphs, \emph{SIAM J. Discrete Math.} \textbf{10} (1997), 447--459.
\href{https://who.paris.inria.fr/Jean-Pierre.Tillich/publications/Ramanujan.pdf}{Author version}.
\href{https://doi.org/10.1137/S0895480195292065}{doi:10.1137/S0895480195292065}.
\bibitem{Tutte}
W. T. Tutte, On the symmetry of cubic graphs, \emph{Canad. J. Math.} \textbf{11} (1959), 621--624.
\href{https://doi.org/10.4153/CJM-1959-057-2}{doi:10.4153/CJM-1959-057-2}.
\bibitem{Voight}
J. Voight, \emph{Quaternion Algebras}, Graduate Texts in Mathematics 288, Springer, 2021.
\href{https://jvoight.github.io/quat-book.pdf}{Online edition, version 1.0.7u}.
\href{https://doi.org/10.1007/978-3-030-56694-4}{doi:10.1007/978-3-030-56694-4}.
\bibitem{Weiss}
A. Weiss, Girths of bipartite sextet graphs, \emph{Combinatorica} \textbf{4} (1984), 241--245.
\href{https://doi.org/10.1007/BF02579225}{doi:10.1007/BF02579225}.
\end{thebibliography}
\end{document}